\documentclass[11pt,a4paper]{amsart}

\usepackage[T1]{fontenc}
\usepackage[utf8]{inputenc}
\usepackage{amsmath,amssymb,amsthm}
\usepackage{graphicx}
\usepackage[a4paper,margin=0.8in,includefoot,footskip=0.45in]{geometry}
\usepackage{todonotes}
\usepackage{microtype}
\usepackage[hidelinks]{hyperref}
\usepackage{enumitem}
\usepackage{needspace}

\usepackage{tikz}
\usetikzlibrary{arrows.meta, positioning, calc}
\usepackage{xcolor}

\definecolor{esolid}{RGB}{208,225,253}
\definecolor{prescience}{RGB}{254,202,202}
\definecolor{msolid}{RGB}{254,240,138}
\definecolor{categoricity}{RGB}{187,247,208}
\definecolor{theorybox}{RGB}{226,232,240}

\swapnumbers
\newtheoremstyle{boldheadplain}
  {1.2\baselineskip}{0.7\baselineskip}
  {\itshape}{}{\bfseries}{.}{.5em}{}
\newtheoremstyle{boldheadupright}
  {1.2\baselineskip}{0.7\baselineskip}
  {\normalfont}{}{\bfseries}{.}{.5em}{}

\theoremstyle{boldheadplain}
\newtheorem{theorem}{Theorem}[section]
\newtheorem{lemma}[theorem]{Lemma}
\newtheorem{proposition}[theorem]{Proposition}

\theoremstyle{boldheadupright}
\newtheorem{definition}[theorem]{Definition}
\newtheorem{remark}[theorem]{Remark}

\newtheorem{convention}[theorem]{Convention}
\newcommand{\Repl}{\mathsf{Repl}}
\newcommand{\ZF}{\mathsf{ZF}}
\newcommand{\PA}{\mathsf{PA}}
\newcommand{\KP}{\mathsf{KP}}
\newcommand{\Sep}{\mathsf{Sep}}
\newcommand{\Coll}{\mathsf{Coll}}
\newcommand{\Lset}{\mathcal L_{\mathrm{Set}}}
\newcommand{\Lsetplus}{\mathcal L^{+}_{\mathrm{Set}}}
\newcommand{\LArith}{\mathcal L_{\mathrm{Arith}}}
\newcommand{\parint}{\trianglerighteq_{\mathrm{par}}}

\title[Solidity and Categoricity]{Solidity and Categoricity in Set Theory}

\author[Enayat]{Ali Enayat}
\address{Ali Enayat, Department of Philosophy, Linguistics, and Theory of Science, University of Gothenburg, Sweden}
\email{ali.enayat@gu.se}
\author[ \L{}e\l{}yk]{Mateusz \L{}e\l{}yk}
\address{Mateusz \L{}e\l{}yk, Faculty of Philosophy, University of Warsaw, Poland}
\email{mlelyk@uw.edu.pl}
\author[Molenda]{Jakub Molenda}
\address{Jakub Molenda, Faculty of Philosophy, University of Warsaw, Poland}
\thanks{Mateusz \L{}e\l{}yk is supported by the National Science
Centre, Poland (NCN), under grant no.~2022/46/E/HS1/00452.}
\email{j.molenda3@student.uw.edu.pl}
\date{\today}

\makeatletter
\def\section{\@startsection{section}{1}{\z@}%
  {1.5\baselineskip}{0.8\baselineskip}%
  {\normalfont\large\bfseries\scshape\centering}}
\def\subsection{\@startsection{subsection}{2}{\z@}%
  {1.2\baselineskip}{0.5\baselineskip}%
  {\normalfont\normalsize\bfseries\scshape}}
\makeatother

\begin{document}
\begin{abstract}
\noindent We investigate several categoricity-like properties of scheme
templates, including moderate solidity and generalized solidity. Our principal results concern two
scheme templates whose instances axiomatize $\ZF$: the \emph{Replacement}
template and the \emph{Replacement--Tarski} template, obtained from the former
by adjoining a conjunct expressing Tarski's undefinability theorem. Our results include the following two:

\medskip

\begin{enumerate}
\item [(1)] The Replacement template is moderately solid; this isolates a natural feature of $\mathsf{ZF}$ that encompasses both the solidity of $\mathsf{ZF}$ and the internal
categoricity of its usual schematic presentation.\\

\item [(2)] The Replacement--Tarski template is generalized
solid; this resolves a question left open in earlier work.
\end{enumerate}
\end{abstract}
\maketitle

\begingroup
\small
\setlength{\parskip}{0pt}
\makeatletter
\let\original@l@section\l@section
\renewcommand{\l@section}[2]{%
  \original@l@section{\textnormal{\scshape #1}}{#2}}
\makeatother
\tableofcontents
\endgroup

\newpage

\section{Introduction}

The solidity of $\ZF$, established in \cite{Enayat2016}, and the
internal categoricity of its usual schematic axiomatization, established
by V\"a\"an\"anen \cite{Vaananen2019}, are two manifestations of the
categoricity-like behavior of $\ZF$ in first-order logic. The former
concerns interpretability between models of $\ZF$, whereas the latter
concerns models of the Replacement scheme in expanded languages.
This paper grew out of an attempt to find a common generalization of
these two results. In pursuit of this aim, we build on the notions
of \emph{expansion solidity} ($e$-solidity) and
\emph{generalized solidity} ($g$-solidity),
introduced in \cite{EnayatLelyk2024}, and
introduce two new notions for scheme templates:
\emph{moderate solidity} ($m$-solidity), a
weakening of $e$-solidity, and \emph{prescience}.

Our principal results concern two scheme templates whose instances
axiomatize $\ZF$ : the Replacement template $\tau_{\Repl}$ (Definition \ref{basic_templates}) and the
Replacement--Tarski template
$\tau_{\mathsf{Repl+Tarski}}$ (Definition \ref{Replacement--Tarski_template}), both introduced in
\cite{EnayatLelyk2024}. The latter is obtained
from the former by adjoining a conjunct expressing Tarski's
undefinability theorem.
We prove that
\[
\tau_{\Repl}\text{ is $m$-solid and prescient}
\qquad
(\text{Theorems~\ref{m_solidity_of_replacement}
and~\ref{prescience_of_replacement}}).
\]
The $m$-solidity of $\tau_{\Repl}$ fulfills the original
aim of the paper since by general results established in Section~2
(Proposition~\ref{m_implies_solidity} and
Theorem~\ref{m_implies_internal_categoricity}) the solidity of $\ZF$
and the internal categoricity of its usual
schematic axiomatization both follow from the
$m$-solidity of the Replacement template.
Thus moderate solidity brings these two
previously separate results under a common
conceptual framework.

Turning to the Replacement--Tarski template,
the claim in \cite{EnayatLelyk2024}
that this template is $g$-solid and strongly
internally categorical was withdrawn in
\cite{EnayatLelykCorrigendum}.
We establish that
\[
\tau_{\mathsf{Repl+Tarski}}\text{ is $g$-solid}
\qquad(\text{Theorem~\ref{g_solidity_RT}}).
\]
The question of the strong internal categoricity of $\tau_{\mathsf{Repl+Tarski}}$ remains open.

The proofs of the $m$-solidity and prescience
of the Replacement template have a common
ingredient: a refinement of the rank-comparison
argument used in establishing the solidity
of $\ZF$. A related rank-comparison result
was obtained in \cite[Lemma~5.2]{GruzaLelyk2025}
in the setting of predicative comprehension;
we compare the two results in Section~4.

The prescience of the Replacement template
depends essentially on the scope of the
definable predicates admitted in the notion
of accommodation. Using Cohen forcing, we show
in Theorem~\ref{cohen_weak_accommodation} that
there is an interpretation of a model of $\ZF$
in another model of $\ZF$ that accommodates
the Replacement template with respect to all
predicates definable in the ambient model using
parameters from the interpreted model, but not
with respect to all parametrically definable
predicates in the ambient model. Moreover,
neither alternative in the definition of
prescience holds for this interpretation.
In particular, prescience fails when
accommodation is restricted to parameter-free
definable predicates.

Alongside these results concerning particular
scheme templates, we establish several general
relationships among the categoricity-like
notions under consideration. For a scheme
template $\tau$ in a language $\mathcal L$,
these include the following implications:
\[
\begin{alignedat}{2}
\tau\text{ is }e\text{-solid}
&\quad\Longrightarrow\quad
  \tau\text{ is }m\text{-solid}
&\qquad&\text{(Proposition~\ref{e_implies_m})},\\[4pt]
\tau\text{ is }m\text{-solid}
&\quad\Longrightarrow\quad
  \tau\text{ is internally categorical}
&&\text{(Theorem~\ref{m_implies_internal_categoricity})},\\[4pt]
\tau\text{ is }m\text{-solid}
&\quad\Longrightarrow\quad
  \tau[\mathcal L]\text{ is solid}
&&\text{(Proposition~\ref{m_implies_solidity})},\\[4pt]
\tau\text{ is prescient}
&\quad\Longrightarrow\quad
  \tau[\mathcal L]\text{ is solid}
&&\text{(Theorem~\ref{prescience_implies_solidity})}.
\end{alignedat}
\]

The paper is organized as follows.

\begin{itemize}
\item Section~2 introduces the relevant notions and establishes their general relationships. The induction template $\tau_{\mathsf{Ind}}$,
whose instances axiomatize $\PA$, serves as
an illustration of the general framework. The $g$-solidity, $e$-solidity, and hence $m$-solidity of this
template follow from results in
\cite{EnayatLelyk2024}; we establish its
prescience as well
(Proposition~\ref{induction_positive_properties}). We use Cohen forcing to show that
parameter-free accommodation is strictly weaker than parametric accommodation
for $\tau_{\Repl}$, and that the corresponding parameter-free version
of prescience fails (Theorem~\ref{cohen_weak_accommodation}).

\item Section~3 examines the Vaught and Collection
templates introduced in \cite{EnayatLelyk2024},
each of which has a set-theoretic version whose
instances axiomatize $\ZF$ and an arithmetical
version whose instances axiomatize $\PA$.
While none of the four templates is $m$-solid
(Proposition~\ref{alternative_presentations_not_m_solid}),
their behavior with respect to prescience is more
varied. Neither set-theoretic template is prescient
(Propositions~\ref{vaught_not_prescient}
and~\ref{collection_prescience_counterexample}),
whereas in arithmetic the Collection template is
prescient and the Vaught template is not
(Propositions~\ref{arithmetical_collection_prescient}
and~\ref{arithmetical_vaught_not_prescient}).
As a consequence, prescience implies neither
internal categoricity nor $m$-solidity
(Section~\ref{arithmetical_counterparts}).

\item Section~4 establishes the prescience and
$m$-solidity of the Replacement template.

\item Section~5 establishes the $g$-solidity of
the Replacement--Tarski template by combining
a flattening result for accommodations with
the $e$-solidity of the template.

\item The Appendix presents the model-theoretic form of Tarski's undefinability theorem used in several proofs, including its application to finite reducts of expanded structures. The proof of this form of Tarski's theorem is considerably simpler than that of its syntactic counterpart.
\end{itemize}

\medskip

\textbf{Acknowledgment.}
The authors used ChatGPT for editorial assistance, LaTeX preparation,
and discussion of mathematical arguments. No novel mathematical
ingredient of the paper was contributed by AI.

\section{Categoricity-like notions for scheme templates}

Our point of departure is the framework of scheme
templates developed in \cite{EnayatLelyk2024}.
We extend this framework by introducing moderate
solidity and prescience, and establish their
relationships with the existing categoricity-like
notions. In this section we illustrate the general implications with
the induction template and then examine parameter-free
accommodation for the Replacement template.

For expanded languages, we use the following suggestive notation: 
Given a language $\mathcal L$, an expansion
$\mathcal L^+$ of $\mathcal L$, and an
$\mathcal L^+$-structure $\mathcal M^+$, we write
$\mathcal M:=\mathcal M^+\upharpoonright\mathcal L$
(the $\mathcal L$-reduct of $\mathcal M^+$). Otherwise, we mostly follow the notation of \cite{EnayatLelyk2024}. In particular:
\begin{enumerate}
        \item Structures are denoted by calligraphic letters $\mathcal M$, $\mathcal N$, and $\mathcal K$, and their universes are denoted by the corresponding Roman letters $M$, $N$, and $K$.
    \item Unless otherwise indicated, definability permits parameters.
    \item $\mathcal M\parint\mathcal N$ means that $\mathcal M$ parametrically interprets $\mathcal N$.
    \item If $\tau$ is an $\mathcal L$-(scheme) template, we use $T_\tau$ to denote the set of all $\mathcal L$-instances of $\tau = \tau[\mathcal L]$.
    \end{enumerate}


\begin{convention}[Parameters]
\label{parameter_convention}
In the conclusions of $m$-, $e$-,
and $g$-solidity and prescience statements,
defining formulae may use only parameters
used to define the interpretations,
accommodations, and isomorphisms in the
hypotheses, together with representatives
of these parameters when passing through
interpretations. The reference to
representatives is needed because, in general,
the elements of an interpreted structure
are equivalence classes of tuples from the
interpreting structure.
This follows the convention for solidity in
\cite{EnayatLelyk2024}.
\end{convention}

\subsection{Accommodation and solidity}
\label{accommodation_and_solidity}

The notion of accommodation provides the framework
for comparing schematic presentations of theories
in the context of interpretability. We recall the
induction and Replacement templates as basic
examples, and introduce moderate solidity alongside
the two notions of solidity studied in
\cite{EnayatLelyk2024}.

\begin{definition}\label{basic_templates}
Let $\LArith$ be the usual language of arithmetic,
and let $\Lset=\{\in\}$ be the language of set theory.

\begin{enumerate}[itemsep=0.5\baselineskip]
\item[(a)] The $\LArith$-template
$\tau_{\mathsf{Ind}}(P)$ is
\[
  \tau_{\mathsf{Ind}}(P):=
  \theta_{\mathsf{PA}}\wedge
  \bigl[(P(0)\wedge
  \forall x(P(x)\rightarrow P(x+1)))
  \rightarrow\forall xP(x)\bigr],
\]
where $\theta_{\mathsf{PA}}$ is the conjunction of the
finitely many nonschematic axioms of $\PA$, i.e., the axioms of Robinson's $\mathsf{Q}$.

\item[(b)] The $\Lset$-template
$\tau_{\Repl}(P)$ is
\[
  \tau_{\Repl}(P):=
  \theta_{\ZF}\wedge\Repl(P),
\]
where $\theta_{\ZF}$ is the conjunction of
the finitely many nonschematic axioms of
$\ZF$, i.e., Extensionality, Empty Set,
Pairing, Union, Infinity, Power Set, and
Foundation, and $\Repl(P)$ asserts that if $P$
codes a class function whose domain is a set,
then its range is also a set.
\end{enumerate}
\end{definition}

Thus
\[
  \tau_{\mathsf{Ind}}[\LArith]=\PA,
  \qquad
  \tau_{\Repl}[\Lset]=\ZF.
\]

The notion of accommodation, introduced in \cite[Definition~61]{EnayatLelyk2024}, concerns expansions of an interpreted structure by predicates induced by definable relations in the ambient structure.

\begin{definition}[Accommodation, strong models, and definable traces]
\label{accommodation_strong_model}
\label{coding_convention}
Let $\tau(P)$ be an $\mathcal L$-template, where $P$
is an $l$-ary predicate, and let $\mathcal M^+$ be
an $\mathcal L^+$-structure, with
$\mathcal L\subseteq\mathcal L^+$.
Suppose $\sigma$ is a parametric $k$-dimensional
translation of $\mathcal L$ into $\mathcal L^+$,
and put $\mathcal K:=\sigma(\mathcal M^+)$.

\begin{enumerate}[itemsep=0.5\baselineskip]
\item[(a)] Let $R$ be a fresh predicate of arity $kl$.
Let $\sigma[P/R]$ be the translation of
$\mathcal L\cup\{P\}$ into $\mathcal L^+\cup\{R\}$
which translates $P$ to $R$ and behaves like $\sigma$
otherwise. By $\tau^\sigma$ we denote the following
scheme template:
\[
  (\text{$R$ is a $\sim$-invariant $l$-ary relation
  on $k$-tuples})
  \longrightarrow \tau^{\sigma[P/R]}.
\]
Here $\sim$ is the translation of equality according
to $\sigma$. We say that $\mathcal M^+$ \emph{accommodates} $\tau$
via $\sigma$ if
\[
  (\mathcal M^+,\operatorname{Def}^{kl}(\mathcal M^+))
  \models \forall X\,\tau^\sigma(X/R),
\]
where $\operatorname{Def}^{kl}(\mathcal M^+)$ denotes
the set of parametrically $\mathcal M^+$-definable
subsets of $M^{kl}$. In other words, for each
$X\in\operatorname{Def}^{kl}(\mathcal M^+)$,
\[
  (\mathcal M^+,X)\models\tau^\sigma(X/R).
\]

\item[(b)] An accommodation is a \emph{direct accommodation}
if $\sigma$ is unrelativized and preserves equality.

\item[(c)] The structure $\mathcal M^+$ is a
\emph{strong model} of $\tau$ if it directly
accommodates $\tau$. In particular, if
\[
 \mathcal M^+\models\tau[\mathcal L^+],
\]
then $\mathcal M^+$ is a strong model via its
designated $\mathcal L$-reduct.

\item [(d)] When finite tuples can be coded
definably (as in $\PA$ and $\ZF$), we
suppress arity indices. Thus we write
\[
 \mathcal D_{\mathcal M^+}:=
 \{D\subseteq M:D\text{ is parametrically }
 \mathcal M^+\text{-definable}\}.
\]
If $\sigma$ is one-dimensional, with domain
$K\subseteq M$, and preserves equality, then
condition~(a) is equivalent to
\[
 (\mathcal K,D\cap K)\models\tau(P)
 \qquad(D\in\mathcal D_{\mathcal M^+}).
\]

\item [(e)] We call $D\cap K$, where
$D\in\mathcal D_{\mathcal M^+}$,
an \emph{$\mathcal M^+$-definable trace} on $K$.
We write $\mathcal K^+$ for the expansion
of $\mathcal K$ by all such traces.\footnote{Our use
of the superscript $+$ for expanded-language
structures and the suppression of arity indices
in the presence of definable tuple-coding are
notational conventions of this article.}
\end{enumerate}

\end{definition}

We first recall the notions of $g$-solidity and $e$-solidity introduced in \cite{EnayatLelyk2024}, and then introduce $m$-solidity, a weakening of $e$-solidity.

\begin{definition}\label{solidity_definitions}
Suppose $\tau$ is an $\mathcal L$-template.
\begin{enumerate}[itemsep=0.5\baselineskip]
\item[(a)] $\tau$ is \emph{$g$-solid} iff, for strong models
$\mathcal M^+,\mathcal N^+,\mathcal M_*^+$ of $\tau$ accommodating $\tau$ via
$\sigma_l,\sigma_c,\sigma_r$, respectively,
\[
 \mathcal M^+\parint\mathcal N^+\parint\mathcal M_*^+,
 \qquad F:\sigma_l(\mathcal M^+)\overset{\cong}{\longrightarrow}
                 \sigma_r(\mathcal M_*^+)
\]
with $F$ being $\mathcal M^+$-definable implies that there is an
$\mathcal N^+$-definable isomorphism
\[
 G:\sigma_c(\mathcal N^+)\overset{\cong}{\longrightarrow}
                 \sigma_r(\mathcal M_*^+).
\]
\item[(b)] $\tau$ is \emph{$e$-solid} iff it satisfies (a) when
$\sigma_l,\sigma_c,\sigma_r$ are direct translations.
\item[(c)] $\tau$ is \emph{$m$-solid} iff for all expansions
$\mathcal L_1^+,\mathcal L_2^+\supseteq\mathcal L$ and structures with
\[
 \mathcal M_1^+,\mathcal M_3^+\models\tau[\mathcal L_1^+],
 \qquad \mathcal M_2^+\models\tau[\mathcal L_2^+],
\]
the conditions
\[
 \mathcal M_1^+\parint\mathcal M_2^+\parint\mathcal M_3^+,
 \qquad F:\mathcal M_1^+\overset{\cong}{\longrightarrow}\mathcal M_3^+
\]
(where $F$ is an $\mathcal L_1^+$-isomorphism definable in
$\mathcal M_1^+$) imply the existence of an $\mathcal L$-isomorphism
definable in $\mathcal M_2^+$
\[
 G:\mathcal M_2
 \overset{\cong}{\longrightarrow}
 \mathcal M_3.
\]
\end{enumerate}
\end{definition}

\begin{remark}[Comparison of the three solidity notions]
As observed in \cite[Remark~66]{EnayatLelyk2024}, $e$-solidity admits an equivalent formulation in terms of expansions, which accounts for its name. An $\mathcal L$-template $\tau$ is $e$-solid precisely if, whenever
\[
\mathcal M_i^+\models\tau[\mathcal L_i^+]\qquad(i=1,2,3),
\]
where each $\mathcal L_i^+$ is an expansion of $\mathcal L$, the conditions
\[
\mathcal M_1^+\parint\mathcal M_2^+\parint\mathcal M_3^+
\]
and the existence of an $\mathcal M_1^+$-definable isomorphism
\[
F:\mathcal M_1\overset{\cong}{\longrightarrow}\mathcal M_3
\]
imply the existence of an $\mathcal M_2^+$-definable isomorphism
\[
G:\mathcal M_2\overset{\cong}{\longrightarrow}\mathcal M_3.
\]
Here $\mathcal M_i$ is the $\mathcal L$-reduct of $\mathcal M_i^+$.

To see the equivalence with Definition~\ref{solidity_definitions}(b),
regard each ambient structure as an expansion of the structure supplied by its direct accommodation, naming the relations and operations defined by the corresponding translation. The interpretations extend to these expansions without introducing new parameters in the sense of Convention~\ref{parameter_convention}. The converse follows by taking the natural direct accommodations of the expanded structures.

\end{remark}

\begin{remark}The two successive weakenings of solidity involve different aspects of the configuration. \emph{The distinction between $g$-solidity and $e$-solidity concerns the scope of the accommodations}: in the latter, the accommodations are required to be direct. \emph{The distinction between $e$-solidity and $m$-solidity concerns the strength of the initial isomorphism hypothesis:} in the latter, the first and third ambient structures must have a common language, and $F$ must preserve not only their basic structure but also their additional structure. The conclusion remains unchanged in passing from $e$-solidity to $m$-solidity.
\end{remark}

\subsection{Prescience}
\label{prescience_subsection}

The notion that we are about to introduce concerns the properties of nontrivial accommodations of a given scheme $\tau$ in a model of $T_{\tau}$. The central question
is whether, in the absence of a definable
isomorphism between the two structures, the
ambient structure can define a satisfaction
predicate for the interpreted structure that is
correct for all standard formulae, uniformly
in their assignments.

\begin{definition}\label{prescience_definition}
Let $\tau$ be an $\mathcal L$-template such that
$T_\tau$ is sequential, and fix a coding of standard
$\mathcal L$-formulae and finite assignments.
We use the notion of accommodation from
Definition~\ref{accommodation_strong_model}(a).

The template $\tau$ is \emph{prescient} iff whenever
\[
 \mathcal M\models T_\tau,\qquad
 \mathcal M\text{ parametrically accommodates }\tau
 \text{ via }\sigma,\qquad
 \mathcal K:=\sigma(\mathcal M),
\]
exactly one of the following holds\footnote{The two alternatives are
mutually exclusive by Tarski's undefinability theorem.}:
\begin{enumerate}
\item[(a)] There is an $\mathcal M$-definable
predicate $S$ such that
\[
 (\mathcal K,S)\models\mathrm{USB}^{-}.
\]

\item[(b)] There is an $\mathcal M$-definable
isomorphism
\[
 \mathcal M\overset{\cong}{\longrightarrow}\mathcal K.
\]
\end{enumerate}

Here $\mathrm{USB}^{-}$ consists of the
uniform satisfaction biconditionals
\[
 \forall\bar a\,
 \bigl(S(\ulcorner\varphi\urcorner,
          \langle\bar a\rangle)
 \leftrightarrow\varphi(\bar a)\bigr),
\]
for standard $\mathcal L$-formulae
$\varphi(\bar x)$, evaluated in $\mathcal K$,
with $\bar a$ ranging over $K^{|\bar x|}$.
The minus superscript emphasizes that no additional
induction or other schematic axioms in the language
expanded by the satisfaction predicate are required.
No compositional conditions are imposed on
nonstandard formula codes. In both (a) and (b),
the defining formulae may use only the parameters
occurring in the interpretation $\sigma$.
\end{definition}

\begin{remark}[Comparison with Visser's restricted interpretations]
\label{visser_restricted_remark}
The satisfaction-predicate alternative in our definition of prescience
can be viewed as a model-theoretic, uniform counterpart of Visser's
notion of a \emph{strongly sententially restricted interpretation}
\cite[Section~3.4]{VisserEnayatTheories}. Prescience, however, concerns
accommodations and includes the additional alternative of a definable
isomorphism.

Whereas Visser's notion requires a single formula to capture the
translations of all sentences of the interpreted theory, clause~(a) of
Definition~\ref{prescience_definition} requires a single definable
predicate to capture satisfaction for all standard formulae of the
interpreted structure, uniformly in their assignments.

Visser establishes the equivalence of sententially restricted and
strongly sententially restricted interpretations when the interpreting
theory is sequential and recursively enumerable
\cite[Theorem~3.11]{VisserEnayatTheories}.
\end{remark}

\subsection{Implications among categoricity-like notions}
\label{general_implications}

We establish how the notions introduced in the
preceding two subsections relate to solidity
and internal categoricity. Besides clarifying
the relationships among these notions, the
results provide criteria for establishing the
failure of certain categoricity-like properties
in Section~\ref{alternative_presentations}. 

The following two propositions follow immediately
from Definition~\ref{solidity_definitions}.
\begin{proposition}
\label{e_implies_m}
Every $e$-solid scheme template is $m$-solid.
\end{proposition}

\begin{proposition}
\label{m_implies_solidity}
If an $\mathcal L$-scheme template $\tau$ is $m$-solid, then
$T_\tau=\tau[\mathcal L]$ is solid.
\end{proposition}

\begin{theorem}
\label{m_implies_internal_categoricity}
Every $m$-solid scheme template is internally categorical.
\end{theorem}

\begin{proof}
Let $\mathcal A$ be an expansion of two copies
$\mathcal L_r,\mathcal L_b$ of $\mathcal L$, with
\[
  \mathcal A_r\models\tau[\mathcal L_r\cup\mathcal L_b],
  \qquad
  \mathcal A_b\models\tau[\mathcal L_r\cup\mathcal L_b].
\]
Apply $m$-solidity to
\[
  \mathcal A_r\parint\mathcal A_b\parint\mathcal A_r,
  \qquad
  F=\operatorname{id}_A,
\]
where the interpretations are identities on $A$.
We obtain an $\mathcal A$-definable isomorphism
\[
  G:\mathcal A_b
  \overset{\cong}{\longrightarrow}
  \mathcal A_r,
\]
as required.
\end{proof}





\begin{theorem}
\label{prescience_implies_solidity}
If an $\mathcal L$-scheme template $\tau$ is prescient, then the theory
$T_\tau$ is solid.
\end{theorem}

\begin{proof}
Suppose $\mathcal M,\mathcal N,\mathcal M'$ are models of $T_\tau$,
\[
 \mathcal M\parint\mathcal N\parint\mathcal M',\qquad
 F:\mathcal M\overset{\cong}{\longrightarrow}\mathcal M'
 \quad(\mathcal M\text{-definable}).
\]
We claim that $\mathcal N$ accommodates $\tau$ via its interpretation
of $\mathcal M'$.\footnote{This observation is due to Piotr Gruza, originally included in \cite{GruzaLelyk2025}.} Indeed, if $A$ is an $\mathcal N$-definable
predicate on $M'$, put $B:=F^{-1}[A]$. Then $B$ is
$\mathcal M$-definable, and
\[
 (\mathcal M,B)\models\tau(P)
 \ \Longrightarrow\ (\mathcal M',A)\models\tau(P).
\]
By prescience, either
\[
 \text{(i) }\mathcal N\text{ defines }\mathrm{USB}^{-}
 \text{ for }\mathcal M',\qquad
 \text{or (ii) }\mathcal N\cong\mathcal M'
 \text{ definably in }\mathcal N.
\]
Suppose (i) holds, witnessed by an $\mathcal N$-definable
satisfaction predicate $S$ for $\mathcal M'$. Translating $S$ through
$\mathcal M\parint\mathcal N$ and pulling it back along $F$, we obtain
an $\mathcal M$-definable predicate $S^*$ given by
\[
S^*(e,s)\iff S(F(e),F(s)).
\]
Thus, for every standard $\mathcal L$-formula $\varphi(\bar x)$ and
$\bar a\in M^{|\bar x|}$,
\[
\begin{aligned}
S^*(\ulcorner\varphi\urcorner,\langle\bar a\rangle)
&\iff S(\ulcorner\varphi\urcorner^{\mathcal M'},
        \langle F(\bar a)\rangle^{\mathcal M'})\\
&\iff \mathcal M'\models\varphi(F(\bar a))\\
&\iff \mathcal M\models\varphi(\bar a).
\end{aligned}
\]
This contradicts Undefinability of Truth. Hence (ii) holds, as required.
The isomorphism in alternative~(ii) uses only
the parameters of the given interpretation,
as required by Convention~\ref{parameter_convention}.
\end{proof}


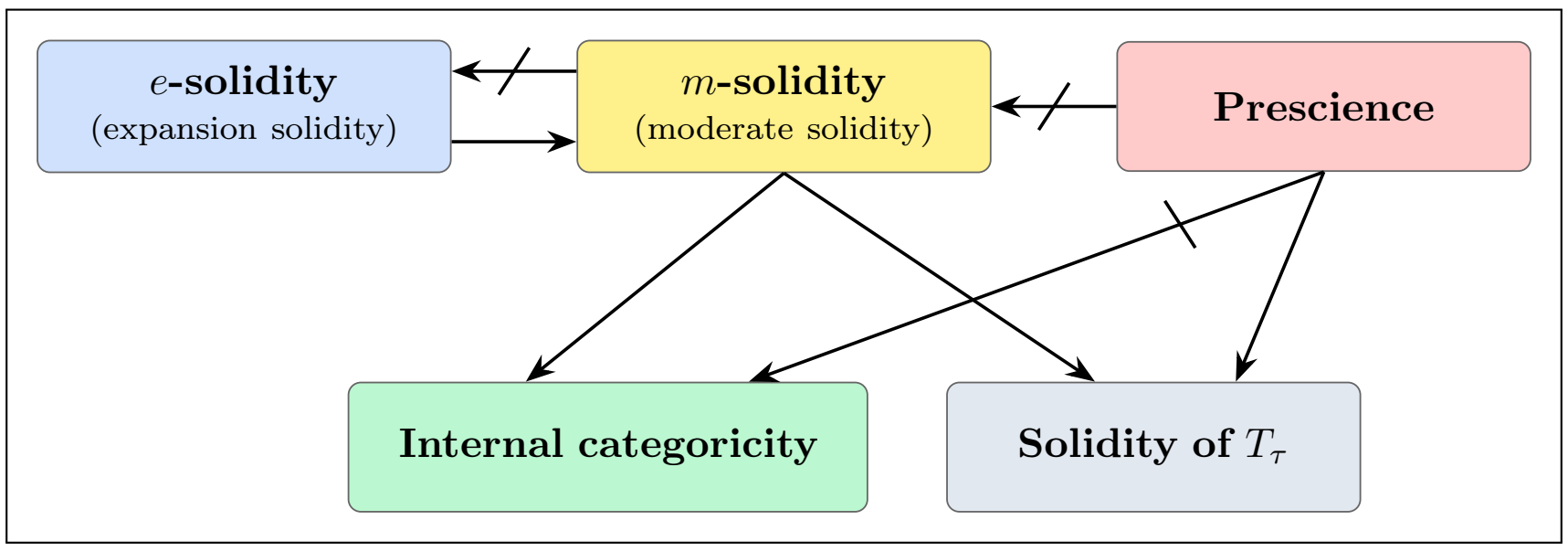
\begin{figure}[htbp]
\centering
\begingroup\setlength{\fboxsep}{6pt}
\fbox{\scalebox{0.85}{\begin{tikzpicture}[
    >=Stealth,
    box/.style={draw=black!60, rounded corners=3pt,
        align=center, font=\small, text width=3.1cm,
        minimum height=1.1cm, inner sep=6pt},
    implication/.style={-{Stealth[length=2.5mm]}, thick}
]
    \node[box, fill=esolid] (esolid) at (0,2.9)
        {\textbf{$e$-solidity}\\[-1pt]
        {\scriptsize (expansion solidity)}};

    \node[box, fill=msolid] (msolid) at (4.6,2.9)
        {\textbf{$m$-solidity}\\[-1pt]
        {\scriptsize (moderate solidity)}};

    \node[box, fill=prescience] (prescience) at (9.2,2.9)
        {\textbf{Prescience}};

    \node[box, fill=categoricity, text width=4.0cm]
        (ic) at (3.1,0)
        {\textbf{\mbox{Internal categoricity}}};

    \node[box, fill=theorybox] (thsol) at (7.75,0)
        {\textbf{Solidity of $T_\tau$}};

    \draw[implication]
        ([yshift=-3mm]esolid.east) --
        ([yshift=-3mm]msolid.west);

    \draw[implication] (msolid.south)
        -- ([xshift=-0.7cm]ic.north);

    \draw[implication] (msolid.south)
        -- ([xshift=-0.5cm]thsol.north);

    \draw[implication] (prescience.south)
        -- ([xshift=0.7cm]thsol.north);

    \draw[implication]
        ([yshift=3mm]msolid.west) --
        coordinate[midway] (slash1)
        ([yshift=3mm]esolid.east);

    \draw[thick]
        ([xshift=-1.3mm,yshift=-2mm]slash1) --
        ([xshift=1.3mm,yshift=2mm]slash1);

    \draw[implication]
        (prescience.west) --
        coordinate[midway] (slash2)
        (msolid.east);

    \draw[thick]
        ([xshift=-1.3mm,yshift=-2mm]slash2) --
        ([xshift=1.3mm,yshift=2mm]slash2);

    \draw[implication]
        (prescience.south) --
        coordinate[pos=0.25] (slash3)
        ([xshift=1.2cm]ic.north);

    \draw[thick]
        ([xshift=-1.3mm,yshift=2mm]slash3) --
        ([xshift=1.3mm,yshift=-2mm]slash3);

\end{tikzpicture}}}\endgroup

\caption{Established implications and non-implications.
The implications follow from Propositions~\ref{e_implies_m}
and~\ref{m_implies_solidity} and
Theorems~\ref{m_implies_internal_categoricity}
and~\ref{prescience_implies_solidity}.
The non-implication from $m$-solidity to $e$-solidity
is witnessed by the Replacement template
(Theorem~\ref{m_solidity_of_replacement} and
\cite[Example~72]{EnayatLelyk2024}).
The non-implication from prescience to $m$-solidity
is witnessed by the arithmetical Collection template
(Propositions~\ref{arithmetical_collection_prescient}
and~\ref{alternative_presentations_not_m_solid}),
which also witnesses the non-implication from
prescience to internal categoricity.}
\label{fig:solidity_diagram}
\end{figure}

We next illustrate the preceding notions and implications
by considering the induction template
$\tau_{\mathsf{Ind}}$
(Definition~\ref{basic_templates}(a)).
In this setting, accommodation has a particularly
transparent interpretation in terms of definable
cuts. This observation also provides a short
proof of the prescience of the induction template,
complementing the results on its solidity-like
properties established in \cite{EnayatLelyk2024}.

\begin{remark}\label{induction_accommodation_example}
For $\tau_{\mathsf{Ind}}$, accommodation via an interpretation of
$\mathcal N\models\PA$ in $\mathcal M$ means that the induction
axiom holds in $\mathcal N$ for every predicate induced by an
$\mathcal M$-definable relation.  Equivalently, $\mathcal N$ has no
proper $\mathcal M$-definable cut.
Cf. \cite[Example~63]{EnayatLelyk2024}.
\end{remark}

\begin{proposition}\label{induction_positive_properties}
The template $\tau_{\mathsf{Ind}}$ is $g$-solid,
$e$-solid, $m$-solid, and prescient.
\end{proposition}

\begin{proof}
By \cite[Theorem~73]{EnayatLelyk2024},
$\tau_{\mathsf{Ind}}$ is $g$-minimalist in the
sense of that paper. Its $g$-solidity and
$e$-solidity therefore follow from
\cite[Theorem~74]{EnayatLelyk2024}, and its
$m$-solidity follows from
Proposition~\ref{e_implies_m}.

For prescience, suppose $\mathcal M\models\PA$ accommodates
$\tau_{\mathsf{Ind}}$ via $\mathcal N=\sigma(\mathcal M)$.
The canonical $\mathcal M$-definable embedding of $\mathcal M$
onto an initial segment of $\mathcal N$ (cf.
\cite[Proposition~11 and Theorem~73]{EnayatLelyk2024})
has an $\mathcal M$-definable image. Accommodation gives
induction for this image, so it is all of $N$.
Thus $\mathcal M\cong\mathcal N$ definably in $\mathcal M$,
with no additional parameters.
\end{proof}

\subsection{Parameter-free accommodation}
\label{parameter_free_accommodation_subsection}

It is well known that restricting the induction scheme of $\PA$ to parameter-free instances does not change its deductive strength. The analogous result holds (with a more complicated proof) for Separation and Replacement in $\ZF$ (see \cite{Levy1974} and the exposition in \cite{SchindlerSchlicht}).

In Definition~\ref{accommodation_strong_model}(a),
accommodation requires the validity of the template
for all parametrically definable predicates in the
ambient structure. A natural question is whether
restricting attention to parameter-free definable
predicates yields a genuinely weaker notion of
accommodation, and whether prescience persists
under this restriction. It is also natural to distinguish between parameters from the child model and arbitrary parameters from the parent model. The following theorem addresses these questions for the Replacement
template, using Cohen forcing.

\begin{definition}\label{Sat(P)}
    We write $\operatorname{Sat}(P)$ for the single
first-order sentence in the language of set theory expanded
by $P$ asserting that $P$ satisfies the
compositional Tarski clauses for all ambient formulae and all appropriate ambient
assignments. $\operatorname{Sat}^{L}(P)$
is the relativization of $\operatorname{Sat}(P)$ to the constructible
universe. 
\end{definition}

\begin{theorem}[Parameter-free accommodation]
\label{cohen_weak_accommodation}
Let $\mathcal K$ be a countable $\omega$-standard model of $\mathsf{ZFC}+\mathsf{V=L}$, and let $c$ be Cohen-generic over $\mathcal K$.
Put
\[
  \mathcal M:=\mathcal K[c].
\]
Then the parameter-free interpretation $\sigma$ of $\mathcal K$
in $\mathcal M$ as its constructible universe satisfies:
\begin{enumerate}
\item[\textup{(}a\textup{)}] $\mathcal M$ accommodates $\tau_{\Repl}$ via $\sigma$
with respect to all predicates definable in $\mathcal M$ using parameters from $K$, but not
with respect to all parametrically definable predicates.
\item[\textup{(}b\textup{)}] There is no $\mathcal M$-definable predicate $S$ such that
\[
  (\mathcal K,S)\models\mathrm{USB}^{-},
\]
and $\mathcal M\not\cong\mathcal K$.
\end{enumerate}
Consequently, $\tau_{\Repl}$ is not prescient when accommodation
is restricted to predicates definable using child-model parameters.\footnote{Thus for the existence of this counterexample, the assumption that $\ZF$ has an $\omega$-standard model suffices, by passing to its constructible universe and taking a countable elementary submodel.}
\end{theorem}

\begin{proof}

\emph{\textup{(}a\textup{)}}
Let $\mathbb P=\operatorname{Add}(\omega,1)^{\mathcal K}$
be Cohen forcing in $\mathcal K$, consisting of finite
partial functions from $\omega$ to $2$,
ordered by reverse inclusion. For a formula $\varphi(\bar x,\bar v)$ and parameters $\bar p$ from $K$,
define its trace $Q_{\varphi,\bar p}$ on $K$ by
\[
 Q_{\varphi,\bar p}(\bar a)
 \iff \mathcal M\models\varphi(\bar a,\bar p)
 \qquad(\bar a\in K).
\]
By homogeneity of $\mathbb P$,
\[
 Q_{\varphi,\bar p}(\bar a)
 \iff \mathcal K\models [\mathbf 1_{\mathbb P}\Vdash
                 \varphi(\check{\bar a},\check{\bar p})].
\]
Since the forcing relation is definable over $\mathcal K$,
so is $Q_{\varphi,\bar p}$, using only $\bar p$. Hence
\[
 (\mathcal K,Q_{\varphi,\bar p})\models\ZF(Q_{\varphi,\bar p}),
\]
and in particular
\[
 (\mathcal K,Q_{\varphi,\bar p})\models
 \tau_{\Repl}(Q_{\varphi,\bar p}).
\]

This establishes that $\mathcal M$ accommodates
$\tau_{\Repl}$ via $\sigma$ with respect to
all predicates definable using parameters from $K$. To conclude (a), observe that separation with respect to parametrically $\mathcal{M}$-defnable sets fails since $c\in M\setminus K$ and $\mathcal{K}$ is a transitive subclass of $\mathcal{M}$.

%

\emph{\textup{(}b\textup{)}} Since $\mathcal K\models \mathsf{V=L}$ and
$\mathcal M\models \mathsf{V\ne L}$, we have
\[
 \mathcal M\not\cong\mathcal K.
\]
It remains to rule out an $\mathcal M$-definable predicate satisfying
$\mathrm{USB}^{-}$ for $\mathcal K$. Suppose, towards a contradiction, that $\theta(e,s,p)$, with
$p\in M$, defines such a predicate $S$.

Since $\mathcal K$ is $\omega$-standard, so is $\mathcal M$. All formula codes are standard, so the uniform satisfaction biconditionals imply the compositional Tarski clauses. Hence
\[
\mathcal M\models\operatorname{Sat}^{L}(S).
\]
Let $G$ be the generic filter determined by $c$, and choose a $\mathbb P$-name $\dot p\in K$ such that $\dot p^G=p$. By the forcing theorem, some $q\in G$ forces
\[
\operatorname{Sat}^{L}(\theta(\cdot,\cdot,\dot p)).
\]
In particular, $q$ forces every standard uniform satisfaction biconditional for the constructible universe, with $S$ replaced by $\theta(\cdot,\cdot,\dot p)$.

Define a binary predicate $T$ in $\mathcal K$,
using the ground-model parameters $q,\dot p$, by
\[
T(e,s)\iff q\Vdash\theta(\check e,\check s,\dot p).
\]

The forcing relation is definable over $\mathcal K$. 
Since the constructible universe of every
$\mathbb P$-generic extension of $\mathcal K$
is precisely $\mathcal K$, we have
\[
\mathcal K\models\varphi(\bar a)
\quad\Longleftrightarrow\quad
\mathcal K\models
[\mathbf 1_{\mathbb P}\Vdash
\varphi^L(\check{\bar a})],
\]
where $\varphi^L$ is obtained from $\varphi$
by relativizing its quantifiers to the
constructible universe.
 Therefore, for every
standard set-theoretic formula $\varphi(\bar x)$ and $\bar a\in K$,
put $e:=\ulcorner\varphi\urcorner$ and $s:=\langle\bar a\rangle$. Then

\[
\begin{aligned}
T(e,s)
&\iff q\Vdash\theta(\check e,\check s,\dot p)\\
&\iff \mathcal K\models\varphi(\bar a).
\end{aligned}
\]
Thus $T$ is a parametrically $\mathcal K$-definable satisfaction predicate for $\mathcal K$,
contrary to Tarski's theorem (Appendix,
Theorem~\ref{appendix_tarski}).  This proves (b) and the final assertion.
Notice that weak homogeneity was used in part~(a)
to establish the definability of
the traces $Q_{\varphi,\bar p}$ in $\mathcal K$.
The main argument in part~(b) uses the forcing theorem
and Tarski's
undefinability theorem.
\end{proof}
\begin{remark} The assumption of $\omega$-standardness of $\mathcal{M}$ in Theorem \ref{cohen_weak_accommodation} can be lifted at the cost of a slightly more complicated argument. When $\mathcal{M}$ is $\omega$-nonstandard, the principal difficulty is that uniform satisfaction biconditionals need not entail compositional satisfaction even at standard depths, due to nonstandard variable indices. However, a general ``normalization'' lemma overcomes this difficulty.
\end{remark}
\section{The Vaught and Collection templates}
\label{alternative_presentations}

The Vaught and Collection templates for $\ZF$
and $\PA$ were introduced in
\cite{EnayatLelyk2024}, where the unexpected
failure of internal categoricity for all four
templates was established. It is therefore natural
to examine their behavior with respect to the
categoricity-like notions introduced in Section~2.
While none of the four templates is $m$-solid,
their behavior with respect to prescience is
more varied.

\subsection{The Vaught and Collection templates:
accommodation and moderate solidity}
\label{vaught_collection_templates}

We recall the set-theoretic and arithmetical
versions of both templates. For the Vaught
templates, we also establish an accommodation
criterion using bounded compositional satisfaction. The failure of internal categoricity for all four templates, established in \cite{EnayatLelyk2024}, also rules out their $m$-solidity.

\begin{definition}
    We write
$\operatorname{Sat}(P,k)$ for the formula that asserts that $P$ satisfies Tarski's compositional clauses for a satisfaction predicate for formulae of
logical depth at most $k$. Here the background language ($\Lset=\{\in\}$ or $\LArith$) in which $\operatorname{Sat}(P,k)$ is formulated will be clear from the context.
\end{definition}

\begin{definition} The \emph{logical depth} of an $\Lset$-formula is the height
of its formation tree, with atomic formulae
assigned depth zero. Let ${\sf Ax}_{\ZF}$ strongly represent\footnote{A formula ${\sf Ax}_{T}(x)$ strongly represents
a primitive recursive axiom predicate for $T$ if,
for every standard natural number $n$, the
underlying theory proves ${\sf Ax}_{T}(\overline n)$
if $n$ codes an axiom of $T$, and proves
$\neg{\sf Ax}_{T}(\overline n)$ otherwise.
In set theory, where there are no numeral terms,
${\sf Ax}_{T}(\overline n)$ abbreviates
$\exists x(\nu_n(x)\wedge{\sf Ax}_{T}(x))$,
where $\nu_n(x)$ is the usual parameter-free
formula defining the $n$-th finite von Neumann
ordinal.} a primitive recursive axiomatization of $\ZF$. Following \cite{EnayatLelyk2024}, the set-theoretic Vaught template $\tau_{\mathsf{Vaught},{\sf Ax}_{\ZF}}(P)$ is the conjunction of $\KP$ and
\[
\forall k\in\omega\Bigl(\operatorname{Sat}(P,k)\longrightarrow
\forall e\bigl((\operatorname{depth}(e)\leq k\land{\sf Ax}_{\ZF}(e))\longrightarrow P(e,\varnothing)\bigr)\Bigr),
\]
Here $\operatorname{depth}(e)$ denotes logical depth.
The instances of this template axiomatize $\ZF$.
\end{definition}

\begin{definition}Let ${\sf Ax}_{\PA}$ strongly represent a primitive
recursive axiomatization of $\PA$.
Write $\operatorname{pdepth}(e)$ for the pure depth (which also takes the formation trees of constituent terms
of the formula coded by $e$ into account).
The arithmetical Vaught template
$\tau_{\mathsf{Vaught},{\sf Ax}_{\PA}}(P)$
is the conjunction of elementary arithmetic $\mathsf{EA}$ and
\[
\forall x\Bigl(\operatorname{Sat}(P,x)\longrightarrow
\forall e\bigl((\operatorname{pdepth}(e)\leq x\land{\sf Ax}_{\PA}(e))\longrightarrow P(e,\varnothing)\bigr)\Bigr).
\]
Here $\mathsf{EA}$ is understood as
$\mathsf{I}\Delta_0+\mathsf{Exp}$.
The instances of this template axiomatize $\PA$;
see \cite{EnayatLelyk2024}.
\end{definition}
The following criterion will be used to establish
accommodation in the counterexamples to prescience
for the Vaught templates in
Sections~\ref{set_theoretic_nonprescience}
and~\ref{arithmetical_counterparts}.

\begin{lemma}
\label{vaught_accommodation_criterion}
Let $T$ be either $\PA$ or $\ZF$, and let ${\sf Ax}_{T}$ strongly represent a primitive recursive axiomatization of $T$. Suppose $\mathcal M$ interprets a model $\mathcal K$ of $T$ via $\sigma$. If no parametrically $\mathcal M$-definable predicate satisfies $\mathrm{USB}^{-}$ for $\mathcal K$, then $\mathcal M$ accommodates $\tau_{\mathsf{Vaught},{\sf Ax}_{T}}$ via $\sigma$.
\end{lemma}
\begin{proof}
Let $P$ be a parametrically $\mathcal M$-definable predicate on $\mathcal K$. Since $\mathcal K\models T$, the first conjunct of the Vaught template is satisfied. Suppose
\[
(\mathcal K,P)\models\operatorname{Sat}(P,k)
\]
for some internal natural number $k$. If $k$ were nonstandard, then by external
induction on formula complexity, $P$ would
satisfy $\mathrm{USB}^{-}$, contrary to our
hypothesis. Hence $k$ is standard. So, by external induction up to $k$, $P$ must deem true all axioms in ${\sf Ax}_{T}$ of pure depth at most $k$.
\end{proof}

The \emph{set-theoretic Collection template}
$\tau^{\mathsf{Set}}_{\mathsf{Coll}}(P)$ of
\cite[Definition~55]{EnayatLelyk2024}
consists of $\KP$ together with
\[
 \forall x\bigl(
   \forall y\in x\,\exists z\,P(y,z)
   \;\longrightarrow\;
   \exists b\,\forall y\in x\,\exists z\in b\,P(y,z)
 \bigr).
\]
Its instances also axiomatize $\ZF$, since
full Collection together with
$\Delta_0$-Separation yields full Separation.

The \emph{arithmetical Collection template} $\tau^{\mathsf{Arith}}_{\mathsf{Coll}}(P)$ is the conjunction of elementary arithmetic $\mathsf{EA}$ and
\[
\forall a\bigl(\forall x<a\,\exists y\,P(x,y)\longrightarrow\exists b\,\forall x<a\,\exists y<b\,P(x,y)\bigr).
\]
Its instances axiomatize $\PA$; see \cite[Definition~55]{EnayatLelyk2024}.

\begin{proposition}
\label{alternative_presentations_not_m_solid}
Neither the Vaught template nor the Collection template is $m$-solid, in either the arithmetical or the set-theoretic setting.
\end{proposition}
\begin{proof}
By \cite[Theorems~52 and~56 and Remark~57]{EnayatLelyk2024}, none of these four templates is internally categorical. Apply Theorem~\ref{m_implies_internal_categoricity}.
\end{proof}

\subsection{Failure of prescience of the
set-theoretic Vaught and Collection templates}
\label{set_theoretic_nonprescience}

A single internal ultrapower construction witnesses
the failure of prescience for both set-theoretic
templates. The arguments establishing accommodation
are different: for the Vaught template we use
Lemma~\ref{vaught_accommodation_criterion}, whereas
for the Collection template we exploit the
set-likeness of the internal ultrapower and the
bounding of ambient sets in it.

\begin{proposition}
\label{vaught_not_prescient}
The template $\tau_{\mathsf{Vaught},{\sf Ax}_{\ZF}}$ is not prescient.
\end{proposition}
\begin{proof}
Since $\mathsf{ZFC}+\mathsf{V=L}$ has definable Skolem functions, it has a pointwise definable model $\mathcal M$. Let $U\in M$ be a nonprincipal ultrafilter on $\omega$ in the sense of $\mathcal M$, and let $\mathcal K$ be the internal ultrapower of $\mathcal M$ modulo $U$, as in the counterexample to Claim~6 of \cite{EnayatLelykCorrigendum}.

The internal ultrapower $\mathcal K$ is
interpretable in $\mathcal M$ using $U$ as
a parameter. Moreover, by \L{}o\'s's theorem, the canonical $\mathcal M$-definable embedding
\[
j:\mathcal M\longrightarrow\mathcal K,\qquad a\longmapsto[\bar a]_U,
\]
is elementary, where $\bar a$ is the constant function with value $a$. Since $[\operatorname{id}_\omega]_U\notin j[M]$, the embedding $j$ is not surjective.

By the undefinability of truth theorem, the existence of the $\mathcal M$-definable
elementary embedding $j$ rules out any
parametrically $\mathcal M$-definable predicate
satisfying $\mathrm{USB}^{-}$ for $\mathcal K$. On the other hand, the Vaught accommodation criterion (Lemma~\ref{vaught_accommodation_criterion}) assures us that $\mathcal M$ accommodates the Vaught template via its interpretation of $\mathcal K$.

Finally, since $\mathcal M$ is pointwise definable
and $j$ is elementary, $j[M]$ consists precisely
of the parameter-free definable elements of
$\mathcal K$. Since $j[M]\subsetneq K$,
$\mathcal K$ is not pointwise definable,
and hence $\mathcal M\not\cong\mathcal K$.
Therefore neither alternative in
Definition~\ref{prescience_definition} holds.
\end{proof}

\begin{proposition}
\label{collection_prescience_counterexample}
The template
$\tau^{\mathsf{Set}}_{\mathsf{Coll}}$ is not prescient.
\end{proposition}

\begin{proof}
Let $\mathcal M$, $U$, $\mathcal K$, and
$j:\mathcal M\longrightarrow\mathcal K$
be as in the proof of
Proposition~\ref{vaught_not_prescient}.
By Scott's trick, we may assume that the
interpretation $\sigma$ of $\mathcal K$ in
$\mathcal M$ preserves equality.

We first observe that $\mathcal K$ is set-like
from the viewpoint of $\mathcal M$: for every
$a\in K$, the class
\[
  \{x\in K:x\in^{\mathcal K}a\}
\]
is an $\mathcal M$-set. Indeed, if $a$ is
represented by a function $f$ with domain
$\omega^{\mathcal M}$, then every member of $a$
in $\mathcal K$ has a representative whose range
is contained in
$\bigcup\operatorname{ran}(f)\cup\{\varnothing\}$.
The corresponding Scott representatives
therefore form an $\mathcal M$-set.

Moreover, every $\mathcal M$-set $B$ of elements
of $\mathcal K$ is contained in the extension
of some $\mathcal K$-set. To see this, working
in $\mathcal M$, choose an ultrapower
representative $f_y$ for each $y\in B$.
By Collection and Union in $\mathcal M$,
there is a set $b\in M$ containing the ranges
of all the functions $f_y$. Consequently,
\[
  y\in^{\mathcal K}j(b)
  \qquad(y\in B).
\]

We now show that $\mathcal M$ accommodates
$\tau^{\mathsf{Set}}_{\mathsf{Coll}}$ via $\sigma$.
Let $P$ be a parametrically $\mathcal M$-definable
binary predicate on $K$, and suppose that
\[
  (\mathcal K,P)\models
  \forall x\in a\,\exists y\,P(x,y).
\]
By set-likeness and Collection in $\mathcal M$,
there is an $\mathcal M$-set $B\subseteq K$
containing a witness for each member of $a$
in $\mathcal K$. By the preceding observation,
there is $b\in M$ such that
\[
  (\mathcal K,P)\models
  \forall x\in a\,\exists y\in j(b)\,P(x,y).
\]
This establishes the claimed accommodation. As shown in the proof of
Proposition~\ref{vaught_not_prescient},
no parametrically $\mathcal M$-definable
predicate satisfies $\mathrm{USB}^{-}$ for
$\mathcal K$, and $\mathcal M\not\cong\mathcal K$.
Thus neither alternative in
Definition~\ref{prescience_definition} holds.
\end{proof}

\begin{remark}[Alternative proofs via Cohen forcing]
\label{vaught_forcing_alternative}
The failure of prescience for both the
set-theoretic Vaught and Collection templates
can also be established using Cohen forcing.
In the case of the Collection template, the
alternative construction yields a stronger
form of accommodation, in which arbitrary
external binary predicates are admitted.

\smallskip
\noindent
\emph{\textup{(}a\textup{)} The Vaught template.}
Let $\mathcal M$, $\mathcal K$, and $\sigma$
be as in Theorem~\ref{cohen_weak_accommodation}.
By part~(b) of that theorem,
$\mathcal M\not\cong\mathcal K$, and no
parametrically $\mathcal M$-definable predicate
satisfies $\mathrm{USB}^{-}$ for $\mathcal K$.
By Lemma~\ref{vaught_accommodation_criterion},
$\mathcal M$ accommodates
$\tau_{\mathsf{Vaught},{\sf Ax}_{\ZF}}$ via $\sigma$.
Hence neither alternative in
Definition~\ref{prescience_definition} holds.

\smallskip
\noindent
\emph{\textup{(}b\textup{)} The Collection template.}
Let $\mathcal K_0$ be a countable $\omega$-standard model of $\mathsf{ZFC}+\mathsf{V=L}$, and let
\[
\mathcal M_0:=\mathcal K_0[c],
\]
where $c$ is Cohen-generic over $\mathcal K_0$.

By iterating the Keisler--Morley elementary end-extension theorem
\cite{KeislerMorley}, we obtain an $\omega_1$-like elementary end
extension $\mathcal M$ of $\mathcal M_0$. Put
\[
\mathcal K:=L^{\mathcal M},
\]
and let $\sigma$ be the canonical parameter-free interpretation of
$\mathcal K$ in $\mathcal M$. Note that $\mathcal K$ is also
$\omega_1$-like.

We claim that
\[
(\mathcal K,P)\models\tau^{\mathsf{Set}}_{\mathsf{Coll}}(P)
\qquad(P\subseteq K^2).
\]
Suppose
\[
(\mathcal K,P)\models\forall x\in a\,\exists y\,P(x,y).
\]
Since the extension of $a$ in $\mathcal K$ is externally countable,
we may choose a countable family of witnesses
\[
\{y_x:x\in^{\mathcal K}a\},\qquad P(x,y_x).
\]
By the $\omega_1$-likeness of $\mathcal K$, there is an ordinal
$\alpha$ of $\mathcal K$ such that
\[
y_x\in V_\alpha^{\mathcal K}\qquad(x\in^{\mathcal K}a).
\]
Consequently,
\[
(\mathcal K,P)\models\forall x\in a\,\exists y\in V_\alpha\,P(x,y).
\]
In particular, $\mathcal M$ accommodates
$\tau^{\mathsf{Set}}_{\mathsf{Coll}}$ via $\sigma$.

We now show that neither alternative in Definition~\ref{prescience_definition}
holds. Since $\mathcal M_0\models \mathsf{V\ne L}$ and
$\mathcal M_0\prec\mathcal M$, we have
\[
\mathcal M\models \mathsf{V\ne L},\qquad \mathcal K\models \mathsf{V=L}.
\]
Hence $\mathcal M\not\cong\mathcal K$.

By Theorem~\ref{cohen_weak_accommodation}(b), no parametrically $\mathcal M_0$-definable predicate satisfies $\mathrm{USB}^{-}$ for $\mathcal K_0$. Suppose that $\theta(e,s,p)$ defines such a predicate for $\mathcal K$ in $\mathcal M$. Elementary end extensions preserve the natural numbers, so $\mathcal M$ is $\omega$-standard. The uniform satisfaction biconditionals therefore give
\[
\mathcal M\models\exists z\,\operatorname{Sat}^{L}(\theta_z),
\]
where $\theta_z$ abbreviates the predicate defined by $\theta(e,s,z)$. By elementarity the same assertion holds in $\mathcal M_0$, a contradiction.

Thus neither alternative in the definition
of prescience holds.
\end{remark}

\subsection{Prescience and its failure for the
arithmetical Collection and Vaught templates}
\label{arithmetical_counterparts}

The failure of prescience for the set-theoretic
Vaught and Collection templates, established in
Section~\ref{set_theoretic_nonprescience}, raises
the question of whether the same phenomenon
occurs in arithmetic.
We shall see that the two arithmetical templates
introduced in Section~\ref{vaught_collection_templates} behave differently:
the Collection template is prescient, whereas the
Vaught template is not. This contrast also enables
us to settle two questions concerning the relationship
between prescience and the other categoricity-like
notions introduced in Section~2.

\begin{proposition}
\label{arithmetical_collection_prescient}
The template $\tau^{\mathsf{Arith}}_{\mathsf{Coll}}$ is prescient.
\end{proposition}
\begin{proof}
Suppose $\mathcal M\models\PA$ accommodates $\tau^{\mathsf{Arith}}_{\mathsf{Coll}}$ via $\sigma$, and put $\mathcal K:=\sigma(\mathcal M)$. By definable tuple-coding, selection of least representatives, and definable enumeration of the resulting internally unbounded domain, we may assume $K=M$. By \cite[Proposition~11]{EnayatLelyk2024}, there is a canonical $\mathcal M$-definable initial embedding $j:\mathcal M\longrightarrow\mathcal K$, using only the parameters of $\sigma$. If $j$ is surjective, we are done. Otherwise choose $a\in K\setminus j[M]$. Define
\[
f(x)=\begin{cases}j^{-1}(x),&x\in j[M],\\0^{\mathcal K},&\text{otherwise}.\end{cases}
\]
Since $K=M$ and $j[M]$ lies below $a$ in $\mathcal K$, the image under $f$ of the initial segment below $a$ is all of $K$, contrary to Collection for the $\mathcal M$-definable graph of $f$. Thus $j$ is surjective, establishing alternative~(b) of Definition~\ref{prescience_definition}.
\end{proof}

\begin{remark} \text{}
\begin{itemize}
    \item By \cite[Theorem~56 and Remark~57]{EnayatLelyk2024}, the arithmetical Collection template is not internally categorical. Together with Proposition~\ref{arithmetical_collection_prescient}, this shows that prescience implies neither internal categoricity nor $m$-solidity.
    \item The proof of Proposition \ref{arithmetical_collection_prescient} shows more than what is promised by the formulation: we establish that option (b) from the definition of prescience is always realised. This phenomenon was discovered independently in the joint work of the second author with Rasmus Bakken in the context of Bakken's work on so-called trivial schemes.
\end{itemize}
\end{remark}

\begin{proposition}
\label{arithmetical_vaught_not_prescient}
The template $\tau_{\mathsf{Vaught},{\sf Ax}_{\PA}}$ is not prescient.
\end{proposition}
\begin{proof}
By a theorem of Harrington (see \cite{Knight1986}), there is a nonstandard arithmetical model $\mathcal K$ of $\PA$ whose complete theory is not arithmetical. Let $\mathcal M:=\mathbb N$, and let $\sigma$ be the interpretation of $\mathcal K$ in $\mathcal M$ corresponding to its arithmetical presentation.


By the Vaught accommodation criterion (Lemma~\ref{vaught_accommodation_criterion}), $\mathcal M$ accommodates $\tau_{\mathsf{Vaught},{\sf Ax}_{\PA}}$ via $\sigma$.

Finally, since $\mathcal K$ is nonstandard, $\mathcal M\not\cong\mathcal K$. Thus neither alternative in Definition~\ref{prescience_definition} holds.
\end{proof}

\section{Moderate solidity and prescience of the Replacement template}

In this section we establish two principal results of
the paper: the $m$-solidity and prescience of the
Replacement template $\tau_{\Repl}$
(Definition~\ref{basic_templates}(b)).
The proofs of both results draw on the rank-comparison
method developed in the proof of the solidity of
$\ZF$. The rank-comparison method serves different
purposes in the two arguments and in the following section in which the g-solidity of the Replacement-Tarski scheme is established.
In the two-model setting of accommodations,
it yields a dichotomy whose two alternatives
account for the prescience of the Replacement
template. In the three-model setting of
$m$-solidity, the given expanded-language
isomorphism enables us to exclude all but
one of the four cases of the comparison.
In Section~5, the Tarski conjunct of the
Replacement--Tarski template plays a different
role in each of these settings: it eliminates
one alternative of the two-model dichotomy
and provides a more direct obstruction to
one of the cases in the three-model argument.

\begin{lemma}
\label{definable_traces_lemma}
Suppose $\mathcal M=(M,\in^{\mathcal M})\models\ZF$ parametrically
accommodates $\tau_{\Repl}$ via $\sigma$, and put
\[
\mathcal K:=\sigma(\mathcal M).
\]
By definable coding of finite tuples and Scott's trick,
we may replace $\mathcal K$ by an
$\mathcal M$-definably isomorphic copy whose universe
$K$ is a definable subclass of $M$ and whose equality
is actual equality.
Let $\mathcal K^+$ be the expansion of $\mathcal K$ by all
$\mathcal M$-definable traces on $K$, as in
Definition~\ref{coding_convention}.
Then, in the language $\Lsetplus$ of this first-order expansion,
\[
 \mathcal K^+\models
 \Repl(\Lsetplus)
 +\Sep(\Lsetplus)
 +\Coll(\Lsetplus).
\]
\end{lemma}

\begin{proof}
Fix an $\Lsetplus$-formula $\varphi$.  Only finitely many of the
predicates $D\cap K$ occur in $\varphi$; by coding finite tuples,
they can be combined into the trace of one parametrically
$\mathcal M$-definable predicate $D$.  Accommodation therefore yields
\[
 (\mathcal K, D\cap K)\models\Repl(\varphi).
\]
Here $\ZF(\Lsetplus)$ extends Separation and Collection to the language $\Lsetplus$. Since, over the nonschematic axioms of $\ZF$, Replacement is
equivalent to Separation together with Collection, the remaining
assertions follow (cf.~\cite{EnayatLelyk2024}).
\end{proof}

\subsection{Prescience of the Replacement template}

The rank-comparison arguments below are adaptations of the four-case
proof of the solidity of $\ZF$ in
\cite[Theorem~2.1]{EnayatCorrigendum}. To establish prescience, we first compare a model
$\mathcal M$ (the parent) with a model $\mathcal K$ interpreted in it
(the child). Unlike the three-model solidity argument of $\ZF$, this comparison
allows $\mathcal K$ to be isomorphic to a rank
$(V_\kappa,\in)^{\mathcal M}$. Accommodation then ensures that $\kappa$ is $v$-inaccessible in the sense below.

\begin{definition}
\label{v_inaccessibility}
Following Blass, Dimitriou, and L\"owe \cite{BlassDimitriouLowe},
we say that an ordinal $\kappa$ is \emph{$v$-inaccessible} (where $v$
refers to the von Neumann hierarchy) if
\[
 (V_\kappa,\in,X)\models\ZF(X)
 \qquad\text{for every }X\subseteq V_\kappa.
\]
Equivalently, $\kappa>\omega$ is a limit
ordinal and every function $f:a\to\kappa$,
where $a\in V_\kappa$, has range bounded
below $\kappa$.
In the presence of the axiom of choice, this is equivalent to the usual notion
of strong inaccessibility.\footnote{The proof of Lemma~\ref{accommodation_rank_comparison_dichotomy} establishes $v$-inaccessibility directly, without appealing to Choice. For distinctions between notions of inaccessibility in $\ZF$, see \cite{BlassDimitriouLowe}.}
\end{definition}
\begin{lemma}[Rank-comparison dichotomy for accommodation]
\label{accommodation_rank_comparison_dichotomy}
Suppose $\mathcal M=(M,\in^{\mathcal M})\models\ZF$ parametrically
accommodates $\tau_{\Repl}$ via an interpretation whose interpreted model
is $\mathcal K=(K,\in^{\mathcal K})$.  Then exactly one of the following
holds:
\begin{enumerate}
\item[\textup{(}i\textup{)}] for some $v$-inaccessible cardinal
$\kappa$ of $\mathcal M$, there is a
parametrically $\mathcal M$-definable isomorphism
\[
  \mathcal K\cong(V_\kappa,\in)^{\mathcal M};
\]
\item[\textup{(}ii\textup{)}] there is a parametrically $\mathcal M$-definable isomorphism
\[
  \mathcal M\cong\mathcal K.
\]
\end{enumerate}
The parameters in the isomorphisms may be taken from those already used in
the accommodation.
\end{lemma}

\begin{proof}
By Lemma~\ref{definable_traces_lemma}, we may
assume that $K\subseteq M$ and that the
interpretation preserves equality. By Lemma~\ref{definable_traces_lemma}
Separation, Replacement, and Collection hold for all
$\mathcal M$-definable traces on $K$.

For $\alpha\in\operatorname{Ord}^{\mathcal M}$,
$\beta\in\operatorname{Ord}^{\mathcal K}$, let
$\operatorname{Iso}(\alpha,\beta,f)$ say that $f\in M$ codes an
isomorphism
\[
 f:(V_\alpha,\in)^{\mathcal M}\cong
   (V_\beta,\in)^{\mathcal K}.
\]
This is $\mathcal M$-definable, even when
$V_\beta^{\mathcal K}\notin M$. Put
\[
\begin{aligned}
 I&=\{\alpha:\exists\beta\,\exists f\in M\;
             \operatorname{Iso}(\alpha,\beta,f)\},\\
 J&=\{\beta:\exists\alpha\,\exists f\in M\;
             \operatorname{Iso}(\alpha,\beta,f)\}.
\end{aligned}
\]
Here and below, the ordinal quantifiers range over their
respective structures. Extensionality and Foundation give uniqueness
of comparison maps; restriction to ranks gives
\begin{equation}\tag{R1}\label{rank_initial}
 I,J\text{ are nonempty initial segments},
\end{equation}
\begin{equation}\tag{R2}\label{rank_coherence}
 \xi<^{\mathcal M}\alpha\in I\ \Longrightarrow\ f_\xi\subseteq f_\alpha.
\end{equation}

\smallskip
\emph{Successor stages.}
Suppose $\operatorname{Iso}(\alpha,\beta,f)$. For
$a\in V_{\alpha+1}^{\mathcal M}$, expanded Separation in
$\mathcal K$ supplies $b_a$ with
\[
 x\in^{\mathcal K}b_a
 \quad\longleftrightarrow\quad
 \exists y\in^{\mathcal M}a\,[f(y)=x]
 \qquad(x\in K).
\]
Replacement in $\mathcal M$ codes $a\mapsto b_a$ by an
$\mathcal M$-set $f^+$. Conversely, Separation in $\mathcal M$
represents the preimage under $f$ of the members of any
$b\in V_{\beta+1}^{\mathcal K}$. Hence
\[
 \operatorname{Iso}(\alpha+1,\beta+1,f^+),
\]
and therefore
\begin{equation}\tag{R3}\label{rank_successors}
 \alpha\in I\Longrightarrow\alpha+1\in I,
 \qquad\beta\in J\Longrightarrow\beta+1\in J.
\end{equation}

The four cases now follow. Let $F=\bigcup f_\alpha$ denote
the $\mathcal M$-definable union of the coherent stage maps.

\smallskip
\emph{Case 1: $I$ and $J$ are bounded.} Thanks to Separation and Foundation, we can choose $\lambda\in \operatorname{Ord}^{\mathcal M}$ and $\gamma\in \operatorname{Ord}^{\mathcal K}$ to be their respective first omitted
ordinals. By (R3), both are limits. Replacement in $\mathcal M$
collects $\langle f_\alpha:\alpha<\lambda\rangle$; coherence
and the initial-segment property give
\[
 f_\lambda:=\bigcup_{\alpha<\lambda}f_\alpha
 :V_\lambda^{\mathcal M}\cong V_\gamma^{\mathcal K},
\]
contrary to $\lambda\notin I$. Thus
\begin{equation}\tag{R4}\label{rank_unbounded}
 I=\operatorname{Ord}^{\mathcal M}
 \quad\text{or}\quad J=\operatorname{Ord}^{\mathcal K}.
\end{equation}

\smallskip
\emph{Case 2: $I$ is bounded and $J=\operatorname{Ord}^{\mathcal K}$.}
For the first omitted $\lambda\in \operatorname{Ord}^{\mathcal M}$,
\[
 F:V_\lambda^{\mathcal M}\cong\mathcal K.
\]
Let $a\in V_\lambda^{\mathcal M}$ and
$\mathcal M\models f:a\to\lambda$. The trace of the graph
of $f$ on $V_\lambda^{\mathcal M}$ is $\mathcal M$-definable
with parameter $f$. Transporting it along $F$ and applying
Replacement in $\mathcal K$ yields $b\in V_\lambda^{\mathcal M}$
with
\[
 \operatorname{ran}(f)\subseteq b\cap\lambda
 \subseteq\alpha\quad\text{for some }\alpha<\lambda.
\]
Thus $\lambda$ is $v$-inaccessible, and $F^{-1}$ witnesses~(i).

\smallskip
\emph{Case 3: $I=\operatorname{Ord}^{\mathcal M}$ and $J$ is bounded.}
For the first omitted $\gamma\in \operatorname{Ord}^{\mathcal K}$,
\[
 F:\mathcal M\cong V_\gamma^{\mathcal K}.
\]
The satisfaction relation of the set-structure
$V_\gamma^{\mathcal K}$, translated into $\mathcal M$ and
pulled back along $F$, defines truth for $\mathcal M$ in
$\mathcal M$, contradicting Tarski's theorem.

\smallskip
\emph{Case 4: $I=\operatorname{Ord}^{\mathcal M}$ and
$J=\operatorname{Ord}^{\mathcal K}$.}
Then
\[
 F:\mathcal M\cong\mathcal K,
\]
as in~(ii). The constructions use only the accommodation
parameters.
\end{proof}

\begin{remark}
\label{comparison_gruza_lelyk}
Lemma~\ref{accommodation_rank_comparison_dichotomy} is closely related to
\cite[Lemma~5.2]{GruzaLelyk2025}, proved over
$\mathsf{PC}[\mathsf{ZF}_{\mathrm{base}}+\mathsf{Repl}]$.
To compare the statements, expand $\mathcal M$ by the external collection
$\mathcal D_{\mathcal M}$ of all parametrically definable classes.
The resulting two-sorted structure satisfies the indicated predicative
comprehension theory, and accommodation makes $\mathcal K$ a strong model
of the Replacement scheme in that structure.  Hence
\cite[Lemma~5.2]{GruzaLelyk2025} gives an isomorphism
\[
 \mathcal K\cong (V_\kappa,\in)^{\mathcal M}
 \qquad\text{or}\qquad
 \mathcal K\cong\mathcal M,
\]
whose graph belongs to $\mathcal D_{\mathcal M}$, and is therefore
parametrically $\mathcal M$-definable.  The $v$-inaccessibility of $\kappa$ in our lemma follows additionally
from accommodation and Replacement for ambient-definable traces.  The cited lemma does not,
by itself, give our restriction on the parameters defining the
isomorphism; the parent-coded comparison above supplies that restriction.
Conversely, the cited result allows class collections not consisting
solely of definable classes, and is thus more general in its ambient
second-order setting.
\end{remark}

The rank-comparison dichotomy established in
Lemma~\ref{accommodation_rank_comparison_dichotomy}
provides a direct route to the prescience of
the Replacement template. The two alternatives
of the dichotomy correspond precisely to the
two alternatives in the definition of prescience
(Definition~\ref{prescience_definition}).
The key point is the availability of a definable
satisfaction predicate for set-sized structures within $\ZF$.

\begin{theorem}
\label{prescience_of_replacement}
The template $\tau_{\Repl}$ is prescient.
\end{theorem}

\begin{proof}
Suppose $\mathcal M\models\ZF$ accommodates
$\tau_{\Repl}$ via $\sigma$, and put
$\mathcal K:=\sigma(\mathcal M)$.
By the rank-comparison dichotomy (Lemma~\ref{accommodation_rank_comparison_dichotomy}),
either
\[
  \mathcal M\cong\mathcal K
  \quad(\mathcal M\text{-definably}),
\]
or, for some $v$-inaccessible $\kappa$ of
$\mathcal M$, there is an $\mathcal M$-definable
isomorphism
\[
  h:\mathcal K\overset{\cong}{\longrightarrow}
  (V_\kappa,\in)^{\mathcal M}.
\]
In the latter case, let
$\operatorname{Sat}_{V_\kappa}$ be the satisfaction
relation for the $\mathcal M$-set structure
$(V_\kappa,\in)^{\mathcal M}$. Define
\[
  S(e,s)\iff
  \operatorname{Sat}_{V_\kappa}
  (e,h(s)).
\]
Then $S$ is $\mathcal M$-definable and
\[
  (\mathcal K,S)\models\mathrm{USB}^{-}.
\]

Both alternatives satisfy the parameter
restriction of Convention~\ref{parameter_convention}.

\end{proof}

\subsection{Moderate solidity of the Replacement template}

We now adapt the rank-comparison method to the
three-model configuration in the definition of
$m$-solidity (Definition~\ref{solidity_definitions}(c)).
Unlike the comparison in
Lemma~\ref{accommodation_rank_comparison_dichotomy},
the argument must take account of the expanded
languages of the structures involved. The main
additional ingredient is an application of Tarski's
undefinability theorem in an expanded language.
We first treat finite expansions and then pass
to arbitrary expansions by a finite-support argument.

\begin{theorem}
\label{m_solidity_of_replacement}
The template $\tau_{\Repl}$ is $m$-solid.
\end{theorem}

\begin{proof}
\noindent \emph{A. Finite expansions.}
Suppose that $\Lsetplus$ and $\mathcal K^{+}_{\mathrm{Set}}$
are finite relational expansions of $\{\in\}$. Put
$\mathcal M:=\mathcal M^+{\upharpoonright}\Lset$,
$\mathcal N:=\mathcal N^+{\upharpoonright}\Lset$, and
$\mathcal M_*:=\mathcal M_*^+{\upharpoonright}\Lset$. Suppose that
\[
  \mathcal M^+,\mathcal M_*^+\models\ZF(\Lsetplus),
  \qquad
  \mathcal N^+\models\ZF(\mathcal K^{+}_{\mathrm{Set}}).
\]
Suppose
\[
  \mathcal M^+\parint\mathcal N^+\parint\mathcal M_*^+
\]
and let the following $\Lsetplus$-isomorphism be
$\mathcal M^+$-definable:
\[
  i_0:\mathcal M^+\overset{\cong}{\longrightarrow}\mathcal M_*^+.
\]
We seek an $\mathcal N^+$-definable isomorphism
\[
  G:\mathcal N\overset{\cong}{\longrightarrow}\mathcal M_*.
\]

By definable tuple-coding, we may take the interpretations to be
one-dimensional; by Scott's trick, we may also take them to preserve
equality. Thus we may regard
\[
  M_*\subseteq N\subseteq M
\]
as definable classes in the appropriate ambient structures.  Throughout the proof, we observe the parameter restriction of
Convention~\ref{parameter_convention}.

We return to the three-structure configuration of
\cite[Theorem~2.1]{EnayatCorrigendum}. The comparison follows
Lemma~\ref{accommodation_rank_comparison_dichotomy}, but the isomorphism $i_0$ between the first and third structures supplies the relative well-foundedness and
subset-coding properties needed below.

\par\smallskip
\emph{\textup{(}1\textup{)} $N$ is a proper class from the viewpoint of $\mathcal M^+$.}\quad
Otherwise Separation would make $M_*$ an $\mathcal M$-set, and
Replacement applied to $i_0^{-1}$ would make the whole universe $M$ an
$\mathcal M$-set, a contradiction.

\par\smallskip
\emph{\textup{(}2\textup{)} Every nonempty $\mathcal N^+$-definable subclass of $M_*$ has an $\in^{\mathcal M_*}$-minimal element.}  Indeed, its inverse image under
$i_0$ is a nonempty $\mathcal M^+$-definable class, so Separation and
Foundation in $\mathcal M$ yield a minimal element.

\par\smallskip
\emph{\textup{(}3\textup{)} For every $b\in M_*$, every $\mathcal N^+$-definable subclass of the set}
\[
  \{x\in M_*:x\in^{\mathcal M_*}b\}
\]
\emph{is represented by a set of $\mathcal M_*$.} To see this, pull the
subclass back under $i_0$, apply Separation to the $\mathcal M$-set
$i_0^{-1}(b)$, and then apply $i_0$ to the resulting set.

For $\alpha\in\operatorname{Ord}^{\mathcal N}$ and
$\beta\in\operatorname{Ord}^{\mathcal M_*}$, let
\[
\begin{split}
  N_\alpha&=\{x\in N:\mathcal N\models x\in V_\alpha\},\\
  (M_*)_\beta&=\{x\in M_*:\mathcal M_*\models x\in V_\beta\}.
\end{split}
\]
Let $\operatorname{Iso}(\alpha,\beta,f)$ be the
$\mathcal N^+$-definable assertion that $f$ is an $\mathcal N$-set coding
an isomorphism
\[
  (N_\alpha,\in^{\mathcal N})
  \cong((M_*)_\beta,\in^{\mathcal M_*}).
\]
Define
\[
\begin{split}
  I=\bigl\{\alpha\in\operatorname{Ord}^{\mathcal N}:\ &
    \mathcal N\models
    \exists\beta\in\operatorname{Ord}^{\mathcal M_*}
    \exists f\,\operatorname{Iso}(\alpha,\beta,f)\bigr\},\\
  J=\bigl\{\beta\in\operatorname{Ord}^{\mathcal M_*}:\ &
    \mathcal N\models
    \exists\alpha\in\operatorname{Ord}^{\mathcal N}
    \exists f\,\operatorname{Iso}(\alpha,\beta,f)\bigr\}.
\end{split}
\]

As in Lemma~\ref{accommodation_rank_comparison_dichotomy},
$I$ and $J$ are nonempty initial segments and the stage maps are
unique and coherent. The successor step uses (3).  Suppose that $f$ witnesses
$\operatorname{Iso}(\alpha,\beta,f)$ and that
$\mathcal N\models a\in V_{\alpha+1}$.  The observation above supplies
a unique $b_a\in M_*$ satisfying
\[
  x\in^{\mathcal M_*}b_a
  \quad\longleftrightarrow\quad
  \exists y\in^{\mathcal N}a\,[f(y)=x]
  \qquad(x\in M_*).
\]
Replacement in the full language of $\mathcal N^+$ collects the map
$a\mapsto b_a$ into an $\mathcal N$-set.  Conversely, Separation in the expanded language
of $\mathcal N^+$ supplies a set of $\mathcal N$
representing the preimage under $f$ of the
members of any $b\in (M_*)_{\beta+1}$.
This shows that the extended map is surjective.  Thus it witnesses
$\operatorname{Iso}(\alpha+1,\beta+1,f^+)$.

Write $f_\alpha$ for the unique map at stage $\alpha$. Setting
\[
  N_I=\bigcup_{\alpha\in I}N_\alpha,
  \qquad
  (M_*)_J=\bigcup_{\beta\in J}(M_*)_\beta,
\]
we obtain a parametrically $\mathcal N^+$-definable isomorphism
\[
  \Phi:(N_I,\in^{\mathcal N})
       \overset{\cong}{\longrightarrow}((M_*)_J,\in^{\mathcal M_*})
\]
given by
\begin{equation}
\label{replacement_rank_comparison_map}
  \Phi(x)=y
  \quad\longleftrightarrow\quad
  \mathcal N\models
  \exists\alpha\in I\,
  \bigl(x\in V_\alpha\land f_\alpha(x)=y\bigr).
\end{equation}
\smallskip
\noindent
As in the solidity proof of $\ZF$, there are four cases. The
additional issue is Case~2, where the Tarski obstruction must be
formulated in the expanded language.

\emph{Case 1: $I\ne\operatorname{Ord}^{\mathcal N}$ and
$J\ne\operatorname{Ord}^{\mathcal M_*}$.}
Let $\lambda\in \operatorname{Ord}^{\mathcal N}$ and $\gamma\in \operatorname{Ord}^{\mathcal M_*}$ be the first ordinals omitted from $I$ and
$J$, respectively.  The first exists by Separation in $\mathcal N$ and
the second by the relative well-foundedness of $\in^{\mathcal M_*}$.
Both are limit ordinals.  Replacement in $\mathcal N$ collects the
unique maps $f_\alpha$ for $\alpha<^{\mathcal N}\lambda$ into a set.
Their union is an $\mathcal N$-set.  For each
$\delta<^{\mathcal M_*}\gamma$, the definition of $J$ supplies
some $\alpha<^{\mathcal N}\lambda$ whose comparison map is
onto $(M_*)_\delta$.  Since $\gamma$ is a limit ordinal,
every element of $(M_*)_\gamma$ belongs to such a rank.
Thus the union is an isomorphism
\[
  (N_\lambda,\in^{\mathcal N})
  \cong((M_*)_\gamma,\in^{\mathcal M_*}),
\]
contradicting the definition of $\lambda$.

\smallskip
\noindent
\emph{Case 2: $I\ne\operatorname{Ord}^{\mathcal N}$ and
$J=\operatorname{Ord}^{\mathcal M_*}$.}
Let $\lambda\in \operatorname{Ord}^{\mathcal N}$ be the first ordinal omitted from $I$.  Then
\[
  \Phi:(N_\lambda,\in^{\mathcal N})
  \overset{\cong}{\longrightarrow}(M_*,\in^{\mathcal M_*}).
\]
Hence
\[
  j=\Phi^{-1}\circ i_0:
  (M,\in^{\mathcal M})
  \overset{\cong}{\longrightarrow}(N_\lambda,\in^{\mathcal N})
\]
is a parametrically $\mathcal M^+$-definable $\in$-isomorphism.
We now use Tarski's theorem, taking advantage of the finiteness
of $\Lsetplus$. Write
$\Lsetplus=\{\in,R_1,\ldots,R_n\}$, where $R_i$ has arity $k_i$.
Transport each relation $R_i^{\mathcal M_*}$ along $\Phi$ to
$N_\lambda$ by setting
\[
 S_i(\bar a)\quad\longleftrightarrow\quad
 R_i^{\mathcal M_*^+}(\Phi(a_1),\ldots,\Phi(a_{k_i})).
\]
The right-hand side is $\mathcal N^+$-definable. Expanded Separation
in $\mathcal N$ supplies a set $s_i$ coding $S_i$, since
$S_i\subseteq (N_\lambda)^{k_i}$. Thus $\mathcal N$ has a
set code $b$ for the finite $\Lsetplus$-structure
\[
  \mathcal B=(N_\lambda,\in^{\mathcal N}
  {\upharpoonright} N_\lambda,s_1,\ldots,s_n).
\]
By construction,
$j:\mathcal M^+\cong\mathcal B$
is an $\Lsetplus$-isomorphism. Satisfaction for $\mathcal B$
is definable in $\mathcal N$ from $b$. Translating this definition
through the interpretation of $\mathcal N^+$ in $\mathcal M^+$ and
pulling it back along $j$ gives a parametrically
$\mathcal M^+$-definable predicate satisfying
the uniform satisfaction biconditionals for
$\mathcal M^+$ in its own language $\Lsetplus$,
contrary to Tarski's undefinability theorem
(Appendix, Theorem~\ref{appendix_tarski}).
The set code $b$ may be used as a parameter here: it is introduced
only to obtain a contradiction, not to define the isomorphism
required by $m$-solidity. Thus Case~2 is impossible.

\smallskip
\noindent
\emph{Case 3: $I=\operatorname{Ord}^{\mathcal N}$ and
$J\ne\operatorname{Ord}^{\mathcal M_*}$.}
Let $\gamma\in \operatorname{Ord}^{\mathcal M_*}$ be the first ordinal omitted from $J$.  Then
\[
  \Phi:(N,\in^{\mathcal N})
  \overset{\cong}{\longrightarrow}((M_*)_\gamma,\in^{\mathcal M_*}).
\]
Consequently $i_0^{-1}\circ\Phi$ is a parametrically
$\mathcal M^+$-definable bijection from $N$ onto the extension of an
$\mathcal M$-set.  Replacement in $\mathcal M$, applied to its inverse,
makes $N$ an $\mathcal M$-set, contradicting the proper-class
observation.

\smallskip
\noindent
\emph{Case 4: $I=\operatorname{Ord}^{\mathcal N}$ and
$J=\operatorname{Ord}^{\mathcal M_*}$.}
Set $G=\Phi$. Then
\[
  G:(N,\in^{\mathcal N})
  \overset{\cong}{\longrightarrow}(M_*,\in^{\mathcal M_*})
\]
is parametrically $\mathcal N^+$-definable.  Its definition in
\eqref{replacement_rank_comparison_map} uses only the parameters already
occurring in the hypotheses.  Returning to the original interpreted
copies introduces no new parameters.  Finally, $G^{-1}\circ i_0$ gives
the corresponding parametrically $\mathcal M^+$-definable isomorphism
between the first and middle set-theoretic reducts.

\smallskip
\medskip
\emph{B. Arbitrary expansions.}
The preceding argument carries over to arbitrary expanded languages,
except for the use of Tarski's theorem in Case~2 (for more detail, see Remark~\ref{tarski_finite_support} of the Appendix).
Suppose, as in that alternative, that
\[
 j=\Phi^{-1}\circ i_0:
 \mathcal M\overset{\cong}{\longrightarrow}
 (V_\lambda,\in)^{\mathcal N}
\]
is parametrically $\mathcal M^+$-definable. Fix a formula
$\eta(x,y;\bar p)$ defining $j$, and fix the interpretation
$\iota$ of $\mathcal N^+$ in $\mathcal M^+$.

Let $\operatorname{Sat}_{\mathrm{unif}}(z,e,s)$
be a single formula of pure set theory expressing
satisfaction in set-coded structures, uniformly
over all finite relational signatures. Here $z$
codes a structure together with its signature,
$e$ codes a formula in that signature, and $s$
codes an assignment to its free variables. Translate
$\operatorname{Sat}_{\mathrm{unif}}$ through $\iota$, keeping the
variable $z$ free, and use $\eta$ to translate assignments from
$\mathcal M$ to the interpreted $V_\lambda^{\mathcal N}$.
This gives a fixed $\Lsetplus$-formula
\[
 \Theta(e,s,z;\bar p),
\]
where $z$ ranges over representatives in the domain of $\iota$
of codes of finite structures. The formulae defining $\iota$ and
$j$, and hence the finite set of nonlogical symbols occurring in
$\Theta$, have been fixed \emph{before} any finite reduct is chosen.

Choose a finite sublanguage $\mathcal L_{\mathrm{Set},0}\subseteq\Lsetplus$
containing $\in$ and all symbols occurring in $\Theta$.
Transport the interpretations of the finitely many additional
symbols of $\mathcal M_*^+{\upharpoonright}\mathcal L_{\mathrm{Set},0}$
along $\Phi$ to $V_\lambda^{\mathcal N}$. Expanded Separation
in $\mathcal N^+$ supplies set codes for these relations and
hence a code $b_0\in N$ for the resulting finite
$\mathcal L_{\mathrm{Set},0}$-structure $\mathcal B_0$. By construction,
\[
 j:\mathcal M^+{\upharpoonright}\mathcal L_{\mathrm{Set},0}
   \overset{\cong}{\longrightarrow}\mathcal B_0.
\]
Choose a representative $\widetilde b_0\in M$ of $b_0$ under
$\iota$. Substituting $\widetilde b_0$ for the free variable
$z$ in the \emph{already fixed} formula $\Theta$ gives, for
every standard $\mathcal L_{\mathrm{Set},0}$-formula $\varphi(\bar x)$ and
$\bar a\in M$,
\[
 \mathcal M^+\models
 \Theta(\ulcorner\varphi\urcorner,\langle\bar a\rangle,
        \widetilde b_0;\bar p)
 \quad\Longleftrightarrow\quad
 \mathcal M^+{\upharpoonright}\mathcal L_{\mathrm{Set},0}
     \models\varphi(\bar a).
\]
The formula on the left belongs to $\mathcal L_{\mathrm{Set},0}$ (with
parameters from $M$), since $\mathcal L_{\mathrm{Set},0}$ contains the support
of $\Theta$. This contradicts Tarski's theorem applied to the
$\mathcal L_{\mathrm{Set},0}$-reduct. The additional parameter
$\widetilde b_0$ is harmless: it is used only to derive a
contradiction, not to define the isomorphism required by
$m$-solidity.

Thus Case~2 is excluded also for arbitrary expansions;
the remaining cases are unchanged.
\end{proof}

\begin{remark}[Separating the categoricity-like notions]

The Replacement template is not $e$-solid by
\cite[Example~72]{EnayatLelyk2024}, whereas it is
prescient and $m$-solid by
Theorems~\ref{prescience_of_replacement}
and~\ref{m_solidity_of_replacement}, respectively.
Consequently, neither prescience nor $m$-solidity
implies $e$-solidity. In particular, the implication
from $e$-solidity to $m$-solidity established in
Proposition~\ref{e_implies_m} is strict.

In \cite[Example~72]{EnayatLelyk2024}, the interpretation witnessing the failure of $e$-solidity is not an
accommodation of $\tau_{\Repl}$: the inverse of the displayed rank-initial
isomorphism is definable in the ambient structure and maps a set-sized
rank segment onto the whole interpreted universe, contradicting
Replacement were the corresponding trace predicate admitted.  Thus the
failure of $e$-solidity is compatible with prescience.

Recall that, as shown in Section~\ref{arithmetical_counterparts}, prescience implies neither internal categoricity nor $m$-solidity.
\end{remark}

\section{Generalized solidity of the Replacement--Tarski template}

The Replacement--Tarski template $\tau_{\mathsf{Repl+Tarski}}$ was introduced
in \cite{EnayatLelyk2024} in connection with the
investigation of generalized solidity and strong
internal categoricity. As mentioned in the
Introduction, the claims concerning these two
properties were subsequently withdrawn in
\cite{EnayatLelykCorrigendum}.
In this section we establish the $g$-solidity
of the template. In the definition below, $\operatorname{Sat}(P)$ is the single
first-order sentence in the language expanded
by $P$ asserting that $P$ satisfies the
compositional Tarski clauses for all ambient formulae and all appropriate ambient
assignments (as in Definition \ref{Sat(P)}).

\begin{definition} \label{Replacement--Tarski_template} The Replacement--Tarski template $\tau_{\mathsf{Repl+Tarski}}$ of \cite{EnayatLelyk2024} is obtained by adjoining
a conjunct expressing Tarski's
undefinability theorem to the Replacement template. More precisely,
\[
 \tau_{\mathsf{Repl+Tarski}}(P):=
 \tau_{\Repl}(P)\wedge\neg\operatorname{Sat}(P),
\]
where the underlying language is $\Lset$.
\end{definition}

The key to the proof of g-solidity of the Replacement-Tarski scheme is the interaction between Replacement and the Tarski conjunct:
the former enables us to carry out the
rank comparison developed in Section~4,
while the latter rules out the proper-rank
alternative of the rank-comparison dichotomy
(Lemma~\ref{accommodation_rank_comparison_dichotomy}).
We first use this observation to show that every
accommodation in a strong model admits a "flattening"
to a direct accommodation. We then establish
$e$-solidity and combine it with the flattening
result to obtain $g$-solidity.

\subsection{Flattening accommodations}

The induction and Replacement--Tarski templates
share a remarkable property: in a strong model,
every accommodation is definably isomorphic to
any given direct accommodation.
We introduce the notion of flattening to describe
this phenomenon. The Replacement template itself
does not enjoy this property, as we shall see.

\begin{definition}[Flattening an accommodation]\label{flattening_definition}
Suppose $\mathcal A^+$ accommodates a template $\tau$ via $\sigma$.
A \emph{flattening} of $\sigma$ is a direct
accommodation $\delta$ of $\tau$ in $\mathcal A^+$
(in the sense of
Definition~\ref{accommodation_strong_model}(b)),
together with a parametrically
$\mathcal A^+$-definable isomorphism
\[
  h:\sigma(\mathcal A^+)\overset{\cong}{\longrightarrow}
    \delta(\mathcal A^+).
\]
The definition of $h$ may use only the parameters occurring in
$\sigma$ and $\delta$. Thus flattening replaces an accommodated
interpretation, up to definable isomorphism, by a direct one.
\end{definition}

The induction template provides our first illustration of flattening. The argument is essentially the same as that used to establish its prescience in Proposition~\ref{induction_positive_properties}.

\begin{proposition}
Let $\mathcal A^+$ be a strong model of $\tau_{\mathsf{Ind}}$.
Then every accommodation of $\tau_{\mathsf{Ind}}$ in $\mathcal A^+$
admits a flattening to any given direct accommodation of
$\tau_{\mathsf{Ind}}$ in $\mathcal A^+$.
\end{proposition}

\begin{proof}
Let $\sigma$ and $\delta$ be accommodations of $\tau_{\mathsf{Ind}}$
in $\mathcal A^+$, with $\delta$ direct, and put
\[
 \mathcal M:=\delta(\mathcal A^+),\qquad
 \mathcal N:=\sigma(\mathcal A^+).
\]
Since $\delta$ is direct, we may regard $\mathcal A^+$, after a
definitional expansion using the parameters of $\delta$, as an
expansion of $\mathcal M$. Moreover, $\mathcal M$ satisfies induction
for all $\mathcal A^+$-definable predicates.

As in the proof of Proposition~\ref{induction_positive_properties},
there is a canonical $\mathcal A^+$-definable initial embedding
\[
 j:\mathcal M\longrightarrow\mathcal N.
\]
Accommodation via $\sigma$ rules out proper $\mathcal A^+$-definable
cuts of $\mathcal N$, so $j$ is surjective. Its definition uses only
the parameters of $\sigma$ and $\delta$. Hence $(\delta,j^{-1})$
is a flattening of $\sigma$.
\end{proof}

The Replacement--Tarski template exhibits the same behavior, but the role played by the canonical initial embedding in arithmetic is now played by rank comparison.

\begin{lemma}
\label{RT_accommodations_are_direct}
Let $\mathcal A^+$ be a strong model of $\tau_{\mathsf{Repl+Tarski}}$.
Then every accommodation of $\tau_{\mathsf{Repl+Tarski}}$ in $\mathcal A^+$
admits a flattening to any given direct accommodation of
$\tau_{\mathsf{Repl+Tarski}}$ in $\mathcal A^+$.
\end{lemma}

\begin{proof}
Let $\sigma$ and $\delta$ be accommodations of $\tau_{\mathsf{Repl+Tarski}}$
in $\mathcal A^+$, with $\delta$ direct, and put
\[
 \mathcal M:=\delta(\mathcal A^+),\qquad
 \mathcal N:=\sigma(\mathcal A^+).
\]
Since $\delta$ is direct, we may regard $\mathcal A^+$, after a
definitional expansion using the parameters of $\delta$, as an
expansion of $\mathcal M$.

In contrast to the proof of prescience of the Replacement template
(Theorem~\ref{prescience_of_replacement}), where the proper-rank
alternative supplies the required satisfaction predicate, here the
existence of a full compositional satisfaction predicate for the
proper rank will enable us to exclude that alternative.

Apply the parent-coded rank comparison of
Lemma~\ref{accommodation_rank_comparison_dichotomy}.
Accommodation via $\delta$ supplies Replacement and Separation for
the parent-side constructions, while accommodation via $\sigma$
supplies their child-side counterparts. The comparison yields one
of the following:
\[
\begin{array}{ll}
\text{(i)}&\mathcal N\cong\mathcal M;\\[4pt]
\text{(ii)}&\mathcal N\cong(V_\kappa,\in)^{\mathcal M}
\end{array}
\]
for some ordinal $\kappa$ of $\mathcal M$ in the latter case, with
the isomorphisms definable in $\mathcal A^+$ using only the parameters
of $\sigma$ and $\delta$.

Suppose (ii) holds, witnessed by $h$. Since $V_\kappa^{\mathcal M}$
is an $\mathcal M$-set, its internally constructed satisfaction
relation satisfies the Tarski clauses at every internal depth.
Pulling this relation back along $h$, including formula and assignment
codes, gives an $\mathcal A^+$-definable predicate $T$ such that
\[
 (\mathcal N,T)\models\operatorname{Sat}(T).
\]
On the other hand, accommodation of the Replacement--Tarski template
via $\sigma$ gives
\[
 (\mathcal N,T)\models\neg\operatorname{Sat}(T),
\]
a contradiction. Hence (i) holds, and the resulting isomorphism,
together with $\delta$, constitutes a flattening of $\sigma$.
\end{proof}

\begin{remark}
The analogue of the preceding lemma for the Replacement template fails even for models of $\ZF+\mathsf{V=L}$. Suppose $\mathcal M\models\ZF+\mathsf{V=L}$ and $\kappa$ is a strongly inaccessible cardinal of $\mathcal M$. Let $\sigma$ be the canonical interpretation of $(V_\kappa,\in)^{\mathcal M}$ in $\mathcal M$, using $\kappa$ as a parameter. By strong inaccessibility, $\mathcal M$ accommodates $\tau_{\Repl}$ via $\sigma$. However, any flattening would yield an $\mathcal M$-definable bijection between the extension of the $\mathcal M$-set $V_\kappa^{\mathcal M}$ and the entire universe $M$, contradicting Replacement in $\mathcal M$. Thus the proper-rank alternative of the rank-comparison dichotomy (Lemma~\ref{accommodation_rank_comparison_dichotomy}), excluded by the Tarski conjunct in the preceding proof, is a genuine obstruction to flattening for the Replacement template.
\end{remark}

\subsection{Expansion and generalized solidity of the Replacement--Tarski template}

Having established the flattening of accommodations
(Lemma~\ref{RT_accommodations_are_direct}), we now prove
$e$-solidity of the Replacement--Tarski template, from
which $g$-solidity will follow by flattening.
The proof adapts the rank-comparison argument used
to establish the $m$-solidity of the Replacement
template (Theorem~\ref{m_solidity_of_replacement}).
Recall that in the proof of prescience (Theorem~\ref{prescience_of_replacement}), the existence of a definable satisfaction predicate was a desirable outcome of rank comparison. Here, as in the proof of the flattening lemma (Lemma~\ref{RT_accommodations_are_direct}), a full compositional satisfaction predicate instead contradicts the Tarski conjunct. This excludes one of the four cases of the $m$-solidity argument and allows arbitrary expanded languages without a separate finite-support argument.

\begin{theorem}
\label{e_solidity_RT}
The template $\tau_{\mathsf{Repl+Tarski}}$ is $e$-solid.
\end{theorem}

\begin{proof}
We follow the rank-comparison argument used to establish the $m$-solidity of the Replacement template in Theorem~\ref{m_solidity_of_replacement}, but
there are two important differences between the
two settings. First, the given isomorphism between
the first and third set-theoretic structures need
not preserve the additional structure of the
ambient models. Second, the Tarski conjunct of
the Replacement--Tarski template provides a
direct obstruction to Case~2 of the rank
comparison, without requiring an application
of Tarski's undefinability theorem in an expanded
language.

Let $\mathcal A_i^+$, $1\leq i\leq3$, be strong
models of $\tau_{\mathsf{Repl+Tarski}}$ with
direct accommodations $\delta_i$, and put
$\mathcal M_i:=\delta_i(\mathcal A_i^+)$.
Suppose that
\[
 \mathcal A_1^+\parint\mathcal A_2^+
 \parint\mathcal A_3^+,
 \qquad
 i_0:\mathcal M_1\overset{\cong}{\longrightarrow}
 \mathcal M_3,
\]
where $i_0$ is $\mathcal A_1^+$-definable.
We seek an $\mathcal A_2^+$-definable isomorphism
\[
 G:\mathcal M_2\overset{\cong}{\longrightarrow}
 \mathcal M_3.
\]

Since each $\delta_i$ is a direct accommodation,
Replacement, and hence Separation and Collection,
holds in $\mathcal M_i$ for predicates definable
in $\mathcal A_i^+$. Thus the direct accommodations
supply the counterparts of the expanded
Replacement hypotheses used in the proof of
Theorem~\ref{m_solidity_of_replacement}.

By definable tuple-coding and Scott's trick,
we may assume that the interpretations preserve
equality and regard
\[
 M_3\subseteq M_2\subseteq M_1
\]
as definable classes in the appropriate ambient
structures.

\medskip
\noindent
\emph{The preliminary observations.}
The three preliminary observations in the proof
of Theorem~\ref{m_solidity_of_replacement}
remain valid in the present setting:

\begin{enumerate}[label=(\arabic*)]
\item $M_2$ is a proper class from the viewpoint
of $\mathcal M_1$.

\item Every nonempty $\mathcal A_2^+$-definable
subclass of $M_3$ has an
$\in^{\mathcal M_3}$-minimal element.

\item For every $b\in M_3$, every
$\mathcal A_2^+$-definable subclass of
\[
 \{x\in M_3:x\in^{\mathcal M_3}b\}
\]
is represented by a set of $\mathcal M_3$.
\end{enumerate}

Indeed, if $M_2$ were an $\mathcal M_1$-set,
Separation for ambient-definable predicates
would make $M_3$ an $\mathcal M_1$-set.
Replacement applied to $i_0^{-1}$ would then
make the entire universe $M_1$ an
$\mathcal M_1$-set, a contradiction.

For (2) and (3), translate the relevant
$\mathcal A_2^+$-definable predicate into
$\mathcal A_1^+$ and pull it back along $i_0$.
Separation and Foundation in $\mathcal M_1$
give (2), while Separation in $\mathcal M_1$
gives (3).

It is worth noting that these arguments use
only the fact that $i_0$ is a $\in$-isomorphism. They do not require it to preserve
the additional structure of the ambient models.

\medskip
\noindent
\emph{The rank comparison.}
For $\alpha\in\operatorname{Ord}^{\mathcal M_2}$
and $\beta\in\operatorname{Ord}^{\mathcal M_3}$,
let $\operatorname{Iso}(\alpha,\beta,f)$ assert
that $f$ is an $\mathcal M_2$-set coding an
isomorphism
\[
 f:(V_\alpha,\in)^{\mathcal M_2}
 \cong(V_\beta,\in)^{\mathcal M_3}.
\]
This assertion is $\mathcal A_2^+$-definable.
As in the proof of
Theorem~\ref{m_solidity_of_replacement}, put
\[
\begin{aligned}
 I&=\{\alpha:\exists\beta\,\exists f\,
              \operatorname{Iso}(\alpha,\beta,f)\},\\
 J&=\{\beta:\exists\alpha\,\exists f\,
              \operatorname{Iso}(\alpha,\beta,f)\},
\end{aligned}
\]
where the ordinal quantifiers range over the
respective structures and $f$ ranges over $M_2$.

The comparison maps are unique and coherent,
and $I$ and $J$ are nonempty initial segments
of their respective ordinal classes.
The successor-stage argument carries over
verbatim: observation~(3) supplies the required
subsets in $\mathcal M_3$, while Replacement
and Separation for $\mathcal A_2^+$-definable
predicates supply the corresponding constructions
in $\mathcal M_2$.

Taking the union of the coherent comparison maps
yields an $\mathcal A_2^+$-definable isomorphism
\[
 \Phi:(M_2)_I\overset{\cong}{\longrightarrow}
       (M_3)_J,
\]
where
\[
 (M_2)_I=\bigcup_{\alpha\in I}V_\alpha^{\mathcal M_2},
 \qquad
 (M_3)_J=\bigcup_{\beta\in J}V_\beta^{\mathcal M_3}.
\]

We now examine the same four cases as in the
proof of Theorem~\ref{m_solidity_of_replacement}.

\medskip
\noindent
\emph{Case 1: $I$ and $J$ are both bounded.}

Let $\lambda\in \operatorname{Ord}^{\mathcal M_2}$ and $\gamma\in \operatorname{Ord}^{\mathcal M_3}$ be the first ordinals
omitted from $I$ and $J$, respectively.
Their existence follows from Separation in
$\mathcal M_2$ and observation~(2).
By the successor-stage argument, both are
limit ordinals.

Replacement in $\mathcal M_2$ collects the
comparison maps indexed by ordinals below
$\lambda$ into a set. Their union is an
$\mathcal M_2$-set coding an isomorphism
\[
 (V_\lambda,\in)^{\mathcal M_2}
 \cong(V_\gamma,\in)^{\mathcal M_3},
\]
contrary to the choice of $\lambda$.
Thus Case~1 is excluded exactly as in the
proof of $m$-solidity.

\medskip
\noindent
\emph{Case 2: $I$ is bounded and
$J=\operatorname{Ord}^{\mathcal M_3}$.}

Let $\lambda\in \operatorname{Ord}^{\mathcal M_2}$ be the first ordinal omitted
from $I$. Then
\[
 \Phi:(V_\lambda,\in)^{\mathcal M_2}
 \overset{\cong}{\longrightarrow}\mathcal M_3.
\]
Consequently,
\[
 j:=\Phi^{-1}\circ i_0:
 \mathcal M_1\overset{\cong}{\longrightarrow}
 (V_\lambda,\in)^{\mathcal M_2}
\]
is an $\mathcal A_1^+$-definable $\in$-isomorphism.

It is at this point that the present argument
differs substantially from the proof of
Theorem~\ref{m_solidity_of_replacement}.
There, we had to transport the additional
relations of the first expanded structure to
a set-sized structure and apply Tarski's
undefinability theorem in the resulting
expanded language. For arbitrary expansions,
this required a separate finite-support
argument.

Here, by contrast, the Tarski conjunct
concerns only the pure $\in$-language.
Since $V_\lambda^{\mathcal M_2}$ is an
$\mathcal M_2$-set, its internally constructed
satisfaction relation satisfies the
compositional Tarski clauses at every depth
in $\omega^{\mathcal M_2}$.

Translate this satisfaction relation through
the interpretation of $\mathcal A_2^+$ in
$\mathcal A_1^+$ and pull it back along $j$,
including the formula and assignment codes.
We thereby obtain an
$\mathcal A_1^+$-definable predicate $T$ such
that
\[
 (\mathcal M_1,T)\models
 \operatorname{Sat}(T).
\]
But the accommodation of
$\tau_{\mathsf{Repl+Tarski}}$ via $\delta_1$
requires
\[
 (\mathcal M_1,T)\models
 \neg\operatorname{Sat}(T),
\]
a contradiction.

Notice that the contradiction is with the
Tarski conjunct itself, rather than with
Tarski's undefinability theorem applied to
the ambient expanded structure.
In particular, no restriction on the size
of the ambient language is needed.

\medskip
\noindent
\emph{Case 3: $I=\operatorname{Ord}^{\mathcal M_2}$
and $J$ is bounded.}

Let $\gamma\in \operatorname{Ord}^{\mathcal M_3}$ be the first ordinal omitted
from $J$. Then
\[
 \Phi:\mathcal M_2\overset{\cong}{\longrightarrow}
 (V_\gamma,\in)^{\mathcal M_3}.
\]
The composition $i_0^{-1}\circ\Phi$ is an
$\mathcal A_1^+$-definable bijection from $M_2$
onto the extension of an $\mathcal M_1$-set.
Replacement in $\mathcal M_1$, applied to
its inverse, makes $M_2$ an $\mathcal M_1$-set,
contrary to observation~(1).
Thus Case~3 is excluded by the same argument
as in the proof of $m$-solidity.

\medskip
\noindent
\emph{Case 4: $I=\operatorname{Ord}^{\mathcal M_2}$
and $J=\operatorname{Ord}^{\mathcal M_3}$.}

In this remaining case,
\[
 G:=\Phi:\mathcal M_2\overset{\cong}{\longrightarrow}
 \mathcal M_3
\]
is the required $\mathcal A_2^+$-definable
isomorphism.

As in the proof of
Theorem~\ref{m_solidity_of_replacement},
the comparison maps are constructed using
only the parameters occurring in the given
configuration. Any additional parameters used
to derive the contradiction in Case~2 play
no role in the definition of $G$.
Thus the resulting isomorphism satisfies
Convention~\ref{parameter_convention}.

Unlike the proof of $m$-solidity, the present
argument treats finite and infinite ambient
languages simultaneously.
\end{proof}

The two ingredients needed to establish the
$g$-solidity of the Replacement--Tarski template
are now in place: the flattening of accommodations
(Lemma~\ref{RT_accommodations_are_direct}) and the $e$-solidity
of the template (Theorem~\ref{e_solidity_RT}).
Flattening enables us to reduce a general
$g$-solidity configuration to an $e$-solidity
configuration while respecting the parameter
restriction stipulated in
Convention~\ref{parameter_convention}.

\begin{theorem}
\label{g_solidity_RT}
The template $\tau_{\mathsf{Repl+Tarski}}$ is $g$-solid.
\end{theorem}

\begin{proof}
Suppose $\mathcal M^+,\mathcal N^+,\mathcal M_*^+$ are strong models
accommodating the template via $\sigma_l,\sigma_c,\sigma_r$, and
\[
 \mathcal M^+\parint\mathcal N^+\parint\mathcal M_*^+,\qquad
 F:\sigma_l(\mathcal M^+)\overset{\cong}{\longrightarrow}
 \sigma_r(\mathcal M_*^+)
 \quad(\mathcal M^+\text{-definable}).
\]
Choose direct accommodations $\delta_l,\delta_c,\delta_r$
(Definition~\ref{accommodation_strong_model}(b)).
By the flattening result (Lemma~\ref{RT_accommodations_are_direct}), there are definable
isomorphisms

\[
\begin{aligned}
 h_l&:\delta_l(\mathcal M^+)\cong\sigma_l(\mathcal M^+),\\[6pt]
 h_c&:\delta_c(\mathcal N^+)\cong\sigma_c(\mathcal N^+),\\[6pt]
 h_r&:\delta_r(\mathcal M_*^+)\cong\sigma_r(\mathcal M_*^+).
\end{aligned}
\]

In particular,
\[
 h_r^{-1}\circ F\circ h_l:
 \delta_l(\mathcal M^+)\overset{\cong}{\longrightarrow}
 \delta_r(\mathcal M_*^+)
\]
is $\mathcal M^+$-definable. By
the $e$-solidity of the Replacement--Tarski template (Theorem~\ref{e_solidity_RT}), there is an $\mathcal N^+$-definable
\[
 H:\delta_c(\mathcal N^+)\overset{\cong}{\longrightarrow}
 \delta_r(\mathcal M_*^+).
\]
Consequently,

\[
  G:=h_r\circ H\circ h_c^{-1}:
  \sigma_c(\mathcal N^+)
  \overset{\cong}{\longrightarrow}
  \sigma_r(\mathcal M_*^+)
\]

is $\mathcal N^+$-definable. Parameter preservation
follows from Lemma~\ref{RT_accommodations_are_direct}
and Theorem~\ref{e_solidity_RT}, so the
resulting isomorphism satisfies
Convention~\ref{parameter_convention}.

\end{proof}









\appendix
\section{Tarski's undefinability theorem}

In this appendix, we present a particularly simple
model-theoretic formulation of Tarski's undefinability
theorem, whose proof differs markedly from the standard
textbook approach. The latter typically relies on the
G\"odel--Carnap fixed-point lemma, following the
arithmetization of syntax (see, for example,
\cite[\S17.1]{BBJ}). By contrast, the argument given
here is a direct diagonalization that requires neither
the fixed-point lemma nor any assumptions about the
effectiveness or injectivity of the assignment of
formulae to elements of a structure.

We begin with the elementary one-variable formulation
and then derive a more general version, allowing
arbitrary finite tuples of free variables and parameters
in the proposed definition of satisfaction. The
reduction uses constants naming the parameters and a
definable coding of finite tuples. This general
formulation is particularly useful in the proofs of
the main results of the paper, where satisfaction
predicates arise through interpretations and
expansions of structures.

\begin{lemma}
\label{thm:semantic-diagonal}
Let $\mathcal M$ be an $\mathcal L$-structure,
and suppose $
\varphi\longmapsto m_\varphi,
$ is a mapping of one-variable
$\mathcal L$-formulae $\varphi(x)$ to elements $m_\varphi\in M$ 
\textup{(}the map need not be injective or definable in
$\mathcal M$\textup{)}. There is no $\mathcal L$-formula
$S(u,v)$ such that, for every such $\varphi(x)$,
\[
\mathcal M\models
\forall x\bigl(S(m_\varphi,x)
\leftrightarrow\varphi(x)\bigr).
\]
\end{lemma}

\begin{proof}
Suppose otherwise, and put
$R(x)\equiv\neg S(x,x)$ and $r=m_R$.
Then we arrive at the following contradiction:
\[
\mathcal M\models
S(r,r)\leftrightarrow R(r)
\leftrightarrow\neg S(r,r).
\]
\end{proof}

We now use the preceding lemma to rule out a
parametrically definable satisfaction predicate.
For this purpose we resort to a definable pairing
to reduce finite tuples of variables to a single
variable.

\begin{theorem}[Model-theoretic Undefinability of Truth]
\label{appendix_tarski}
\label{cor:general-semantic-tut}

Let $\mathcal M$ be an $\mathcal L$-structure
with a definable pairing function, and suppose $
\varphi\longmapsto m_\varphi
$ is a mapping of $\mathcal L$-formulae $\varphi(\bar x)$
to elements $m_\varphi\in M$
\textup{(}the map need not be injective or definable
in $\mathcal M$\textup{)}. There is no $\mathcal L$-formula $S(u,v,\bar z)$
and no finite sequence $\bar m$ of elements of $M$
such that, for every $\mathcal L$-formula
$\varphi(\bar x)$ and every $\bar a\in M^{|\bar x|}$,
\[
\mathcal M\models
S(m_\varphi,\langle\bar a\rangle,\bar m)
\leftrightarrow\varphi(\bar a).
\]
Here $\langle\bar a\rangle$ denotes the code of
the finite tuple $\bar a$ obtained from the
definable pairing function.
\end{theorem}

\begin{proof}
Suppose, towards a contradiction, that $S(u,v,\bar z)$
and $\bar m\in M^k$ satisfy the above condition. Expand $\mathcal L$ by a tuple $\bar c$ of new
constant symbols naming $\bar m$.
For each one-variable formula $\psi(x)$ of the expanded
language, let $\psi^\circ(x,\bar z)$ be the result of replacing the new constants $\bar c$ by fresh variables $\bar z$. Let \[
S^*(u,x):=S(u,\langle x,\bar c\rangle,\bar c).
\]
It is evident that for every one-variable formula $\psi(x)$ of the language $\mathcal{L}+\bar c$ we have:
\[
(\mathcal M,\bar m)\models S^*(m_{\psi^\circ},x)\leftrightarrow\psi(x).
\]
This contradicts Lemma~\ref{thm:semantic-diagonal},
applied to $(\mathcal M,\bar m)$ with the mapping
$\psi\mapsto m_{\psi^\circ}$.
\end{proof}
\begin{remark}
\label{tarski_finite_support}
For an infinite expanded language, one may
first fix the formula defining the purported
satisfaction predicate and then choose a
finite sublanguage $\mathcal L_0$ containing
all its nonlogical symbols.
Theorem~\ref{appendix_tarski} then applies
to the $\mathcal L_0$-reduct. This is the
finite-support argument used in the proof of
Theorem~\ref{m_solidity_of_replacement}.
\end{remark}

\end{document}